\documentclass[10pt]{article}

\RequirePackage{amsmath}
\RequirePackage{amsfonts}
\RequirePackage{amssymb}
\RequirePackage{hyperref}
\RequirePackage{multirow}
\RequirePackage{algorithm}
\RequirePackage{algpseudocode}
\RequirePackage{graphicx}
\RequirePackage{xcolor}
\RequirePackage{amsthm}
\RequirePackage{amsmath}
\RequirePackage{amsfonts}
\RequirePackage{amssymb}
\RequirePackage{hyperref}
\RequirePackage{multirow}
\RequirePackage{algorithm}
\RequirePackage{algpseudocode}
\RequirePackage{graphicx}
\RequirePackage{xcolor}
\allowdisplaybreaks

\usepackage{dpr_fec,ifthen,dsfont}

\newtheorem{assumption}{Assumption}[section]
\newtheorem{definition}{Definition}[section]
\newtheorem{remark}{Remark}[section]
\newtheorem{theorem}{Theorem}[section]

\numberwithin{equation}{section}

\usepackage{isetechreport}
\def\reportyear{26T}
\def\reportno{028}
\def\revisionno{0}
\def\originaldate{\today}
\def\revisiondate{\today}
\coraltrue
\cvcrfalse

\begin{document}

\title{A Stochastic Quadratic Penalty Method for Constrained Optimization
}

\author{Frank E.~Curtis\thanks{E-mail: frank.e.curtis@lehigh.edu}}
\author{Lingjun Guo\thanks{E-mail: lig423@lehigh.edu}}
\author{Daniel P.~Robinson\thanks{E-mail: daniel.p.robinson@lehigh.edu}}
\affil{Department of Industrial and Systems Engineering, Lehigh University}
\titlepage

\maketitle

%**********
% Abstract
%**********
\begin{abstract}
  A stochastic quadratic penalty algorithm is proposed and analyzed for solving smooth nonconvex optimization problems in which the objective function and those defining both equality and inequality constraints are defined by expectations. Only stochastic objective gradient, constraint function, and constraint Jacobian estimates are assumed to be available. The algorithm has a single-loop structure, requires only one sample for each of these estimates per iteration, and employs prescribed step-size, penalty-parameter, and averaging-weight sequences whose initial values can be chosen without knowledge of either a target accuracy or any problem-dependent constant. A key feature is that recursive variance reduction is employed only for the constraint function estimates, since, unlike for the other estimates, errors in these estimates are magnified by the penalty parameter while introducing bias for inequality constraints. Hence, mean-square Lipschitz continuity is required only of the stochastic constraint functions. Under this assumption and a common constraint regularity condition, it is proved that, from any starting point, the algorithm yields a point that is $\epsilon$-stationary in expectation with worst-case sample complexity $\tilde{\mathcal{O}}(\epsilon^{-6})$. This bound improves upon that known for a comparable penalty method that requires no such assumption, although better bounds are known for methods that require mean-square Lipschitz continuity of all stochastic estimates. It is also proved that the expected constraint violation vanishes at a sublinear rate over the entire sequence of iterates, rather than only at a randomly selected iterate, and that the Lagrange multiplier estimates remain bounded in expectation although the penalty parameters diverge.
\end{abstract}

%**************
% Body of paper
%**************
%************************
% Paper-dependent macros
%************************

%*********
% Section
%*********
\section{Introduction}\label{sec.introduction}

We propose and analyze an algorithm for solving continuous nonlinear optimization problems in which the objective function and those defining both equality and inequality constraints are defined by expectations.  Formulations of this type arise in important applications throughout machine learning and scientific computing.  For example, in physics-informed learning, one aims to fit a model to data subject to constraints that encode physical laws at points over a domain~\cite{basir2022physics}; in fairness-aware learning, one aims to train a prediction model whose expected behavior does not differ substantially between groups in a population~\cite{agarwal2018fair}; in Neyman--Pearson classification, one aims to minimize the rate of one type of classification error subject to a bound on the rate of another~\cite{rigollet2011neyman}; and in continual learning, one aims to improve the performance of a model on new tasks without degrading its performance on previous ones~\cite{li2024retention}. In such settings, both the constraints, as well as the objective function, are data-driven.  Hence, as is typically the case for the objective in large-scale settings, it is intractable to compute constraint function or derivative values exactly, and an algorithm must rely on stochastic estimates of these quantities.

A natural approach in this setting is to employ a penalty function \cite{alacaoglu2024complexity,cui2025exact,li2024retention,yang2026single}, i.e., to minimize a weighted sum of the objective function and a measure of constraint violation, since this allows one to employ stochastic-gradient-type steps as in a method for unconstrained optimization. In this paper, we focus on the classical quadratic penalty function, which has the benefits that it is continuously differentiable, it treats equality and inequality constraints in a uniform manner (without the need for slack variables or an estimate of the set of active constraints), and a stochastic estimate of its gradient can be formed from stochastic objective gradient, constraint function, and constraint Jacobian estimates at the mere cost of a matrix-vector product. That said, this kind of approach presents challenges. First, since the quadratic penalty function is not exact, the penalty parameter needs to increase without bound in order for constraint violation to vanish. Second, errors in the three types of stochastic estimates do not influence the penalty function gradient estimate in the same manner. In particular, the error in the objective gradient estimate is not scaled, whereas the constraint function and Jacobian estimates are multiplied together along with a penalty parameter that diverges.  Moreover, for an inequality constraint, the error due to a constraint function estimate passes through a nonsmooth function, and as a result the penalty function gradient estimate is biased even if the constraint function estimate is unbiased. Consequently, as the penalty parameter increases, it is the error in the (inequality) constraint function estimates, above all, that needs to be controlled.

The algorithm that we propose is designed around these observations. It is a single-loop stochastic quadratic penalty method that employs a recursive variance-reduction technique \cite{cutkosky2019storm} for the constraint function estimates only. On the other hand, the objective gradient and constraint Jacobian estimates are employed directly in each iteration. Overall, each iteration of the method requires only three samples (one for each type of estimate), and no linear systems or other subproblems need to be solved. The price of the variance reduction is that the stochastic constraint function needs to be evaluated at two consecutive iterates for the same sample, and it needs to be Lipschitz continuous in a mean-square sense. No such requirements are imposed on the stochastic objective gradients or constraint Jacobians.  In addition, the step-size, penalty-parameter, and averaging-weight sequences employed by the algorithm are prescribed in advance in a manner that does not require knowledge of either a target accuracy or problem-dependent constants (such as Lipschitz constants or bounds on variances), which are rarely known in practice. To the best of our knowledge, no other single-loop algorithm with a sample complexity guarantee handles stochastic inequality constraints without slack variables while requiring only a constant number of samples per iteration and no target accuracy to be chosen in advance; see Table~\ref{tab.comparison}.

Under a constraint regularity condition of a type that is common in the literature on stochastic penalty methods \cite{alacaoglu2024complexity,li2024retention,yang2026single}, we prove that the number of required samples to generate a point that is $\epsilon$-stationary in expectation (see upcoming Definition~\ref{def.stationary}) is at most $\tilde{\mathcal{O}}(\epsilon^{-6})$. (Our order notation is standard; see~\S\ref{sec.notation} for details.)  We also prove that the expected constraint violation vanishes at a sublinear rate over the entire sequence of iterates---as opposed to merely at an iterate that is selected at random---and that the Lagrange multiplier estimates associated with the iterates remain bounded in expectation despite the fact that they are defined with respect to a penalty parameter sequence that diverges.  We do not claim that this sample complexity is the best known.  Indeed, better or comparable bounds have been proved for other algorithms under different sets of assumptions and with respect to different measures of stationarity; see \S\ref{sec.literature}. Rather, our contribution is to show what can be guaranteed for a simple single-loop algorithm when recursive variance reduction and mean-square Lipschitz continuity are required only of the stochastic constraint function estimates. Admittedly, our guarantees rely on the aforementioned regularity condition, which rules out infeasible stationary points, and on an assumption that the iterates remain in a set over which the problem functions and their derivatives are bounded.  A comparison between our results and others requires a statement of our problem formulation and stationarity measure, which are presented next.

%************
% Subsection
%************
\subsection{Problem Formulation}\label{sec.formulation}

Let $n \in \N{}$ and $m \in \N{}$ be positive integers, let $[m] := \{1,\dots,m\}$, and let $\Ecal$ and $\Ical$ be disjoint subsets of $[m]$ with $\Ecal \cup \Ical = [m]$ that represent the index sets for equality and inequality constraints, respectively. Our problem of interest is the following smooth, nonlinear, and potentially nonconvex constrained optimization problem with equality and inequality constraints:
\bequation\label{prob.main}
  \begin{aligned}
    \min_{x \in \R{n}}\ \ & f(x) := \E^f[\fbar(x,\xi^f)] \\
    \text{s.t.}\ \ & c_i(x) := \E^c[\cbar_i(x,\xi^c)] = 0\ \
      \text{for all}\ \ i \in \Ecal \\
    \text{and}\ \ & c_i(x) := \E^c[\cbar_i(x,\xi^c)] \leq 0\ \
      \text{for all}\ \ i \in \Ical,
  \end{aligned}
\eequation
where $\xi^f$ and $\xi^c$ are random variables with associated probability spaces $(\Xi^f,\Fcal^f,\P^f)$ and $(\Xi^c,\Fcal^c,\P^c)$, respectively, where $\fbar : \R{n} \times \Xi^f \to \R{}$ and $\cbar : \R{n} \times \Xi^c \to \R{m}$, and where each expectation is taken with respect to the distribution of the random variable that appears as an argument.  We refer to $f : \R{n} \to \R{}$ as the objective function and to $c : \R{n} \to \R{m}$, obtained by stacking the scalar functions $c_i$ for all $i \in [m]$ into a vector-valued function, as the constraint function. Throughout the paper, both $f$ and $c$ are assumed to be continuously differentiable, and not necessarily convex.  We denote the gradient of $f$ at $x$ by $\nabla f(x) \in \R{n}$ and the Jacobian of $c$ at $x$ by $\nabla c(x)^T \in \R{m \times n}$, i.e., for all $i \in [m]$, the $i$th column of $\nabla c(x) \in \R{n \times m}$ is $\nabla c_i(x)$.

The challenge in solving \eqref{prob.main} lies in the absence of \emph{exact} function information for both $f$ and $c$, with only sampled function information from $\fbar$ and $\cbar$ being available.  Specifically, given $x \in \R{n}$, a realization of $\xi^f$ can be used to evaluate $\nabla \fbar(x,\cdot)$ to obtain a stochastic objective gradient, and a realization of~$\xi^c$ can be used to evaluate $\cbar(x,\cdot)$ or $\nabla \cbar(x,\cdot)^T$ to obtain a stochastic constraint function value or Jacobian.

For compactness of notation, let us define the function $\Pcal : \R{m} \to \R{m}$ by
\bequation\label{eq.P}
  [\Pcal(v)]_i =
  \begin{cases}
    [v]_i & \text{if $i \in \Ecal$} \\
    \max\{0,[v]_i\} & \text{if $i \in \Ical$}
  \end{cases}
\eequation
for all $(v,i) \in \R{m} \times [m]$, where $[v]_i$ denotes the $i$th element of $v$. A point $x \in \R{n}$ is feasible for \eqref{prob.main} if and only if $\Pcal(c(x)) = 0$.  With $\|\cdot\|$ denoting the Euclidean norm, the value $\|\Pcal(c(x))\|$ is a measure of the constraint violation at any $x \in \R{n}$.

Under a constraint qualification, a local minimizer of \eqref{prob.main} is a Karush--Kuhn--Tucker (KKT) point~\cite{nocedal2006numerical}, i.e., $x \in \R{n}$ for which there exists $y \in \R{m}$ such that
\bequation\label{eq.kkt}
  \nabla f(x) + \nabla c(x) y = 0,\ \ \Pcal(c(x)) = 0,\ \ y_\Ical \geq 0,\ \ \text{and}\ \ y_j c_j(x) = 0\ \ \text{for all}\ \ j \in \Ical.
\eequation
In this paper, we focus on the \emph{sample complexity} of an algorithm for solving \eqref{prob.main}, that is, the number of samples (i.e., realizations of $\xi^f$ and $\xi^c$) accessed in order to find a point that satisfies \eqref{eq.kkt} approximately in the following sense.

\begin{definition}[$\epsilon$-stationary in expectation]\label{def.stationary}
  For any $\epsilon > 0$, a random vector $X \in \R{n}$ is called \emph{$\epsilon$-stationary in expectation} for \eqref{prob.main} if and only if there exists a random vector $Y \in \R{m}$, defined on the same probability space as $X$, such that, almost surely, the $j$th element of $Y$ is nonnegative for all $j \in \Ical$, and such that
  \bequation\label{eq.stationary}
    \E\left[ \|\nabla f(X) + \nabla c(X) Y\| + \|\Pcal(c(X))\| + \sum_{j \in \Ical} |Y_j c_j(X)| \right] \leq \epsilon,
  \eequation
  where $\E$ denotes expectation on the probability space defining $X$ and $Y$.
\end{definition}

Definition~\ref{def.stationary} is related to the KKT system \eqref{eq.kkt} in a stochastic manner.  That is, the three terms in \eqref{eq.stationary} measure violations of the stationarity, feasibility, and complementarity conditions in \eqref{eq.kkt}, respectively, so that the point is required to have an expected KKT residual that is at most $\epsilon$. If $X$ were deterministic and \eqref{eq.stationary} were to hold with $\epsilon = 0$, then $X$ would be a KKT point.  In the context of our algorithm, $X$ is an iterate of the algorithm and $Y$ is a Lagrange multiplier estimate corresponding to $X$. We emphasize that the condition \eqref{eq.stationary} is stated in terms of the first moment of a KKT residual evaluated at $X$ itself.  Other measures of approximate stationarity are employed in the literature on problems with stochastic constraints, and complexity bounds that are stated with respect to different measures are not directly comparable.  We return to this point in the next subsection.

%************
% Subsection
%************
\subsection{Literature Review}\label{sec.literature}

To compare the sample complexity bounds that have been obtained for stochastic algorithms for solving \eqref{prob.main}, one needs to distinguish between three types of measures of approximate stationarity with respect to which such sample complexity bounds have been stated. Let us say that a measure of the first type is, as in Definition~\ref{def.stationary}, the expected value of a KKT residual at the point that is produced by an algorithm. A measure of the second type is the second moment of such a residual, which is required to be at most~$\epsilon^2$. By Jensen's inequality, a guarantee with respect to a measure of the second type implies one with respect to a measure of the first type. A measure of the third type, which is common for nonsmooth problems, requires only that the point that is produced is within a distance proportional to~$\epsilon$ (in expectation or with high probability) of some point at which a KKT residual is at most~$\epsilon$. A guarantee with respect to a measure of the third type does not, in general, imply one with respect to a measure of the first or second type.

For smooth nonconvex problems with only equality constraints (i.e., $\Ecal=[m]$ and $\Ical=\emptyset$), a quadratic penalty algorithm with a STORM~\cite{cutkosky2019storm} variance-reduced averaging step is proposed in~\cite{alacaoglu2024complexity}. It obtains an $\tilde\Ocal(\epsilon^{-5})$ sample complexity with respect to a measure of the first type.  The averaging step is applied to an estimate of the entire gradient of the penalty function.  Correspondingly, the analysis requires that the stochastic objective gradients, constraint functions, and constraint Jacobians all be Lipschitz continuous in a mean-square sense, and that the stochastic constraint functions and Jacobians be uniformly bounded.  In~\cite{shen2025sequential}, a sequential quadratic programming (SQP) approach is proposed that draws a large batch of samples at every iteration (of size~$\Theta(\epsilon^{-4})$). It obtains an $\Ocal(\epsilon^{-6})$ sample complexity without using any variance-reduced averaging step, and hence without any mean-square Lipschitz continuity assumption.  This bound is with respect to a measure of the second type and holds conditioned on an event concerning the penalty parameter sequence.  In addition, the algorithm requires the solution of a linear system in each iteration, and the analysis requires that the singular values of the constraint Jacobians and their estimates be bounded away from zero.  In~\cite{cui2025exact}, an exact penalty method is proposed in which each subproblem is solved by a stochastic prox-linear method that employs variance-reduced estimates and large batches of samples.  With respect to a measure that involves the second moment of the stationarity residual, it requires $\Ocal(\epsilon^{-3})$ stochastic objective gradient and constraint Jacobian evaluations and $\Ocal(\epsilon^{-5})$ stochastic constraint function evaluations, under mean-square Lipschitz continuity assumptions as in~\cite{alacaoglu2024complexity}. More recently, a single-loop method based on Fletcher's augmented Lagrangian function is proposed in~\cite{cui2026fletcher} that requires, in expectation, $\Ocal(\epsilon^{-3})$ evaluations of each of the stochastic objective gradients, constraint functions, and constraint Jacobians with respect to a measure of the first type.  This is the best sample complexity known to us for this setting.  It requires, in addition to mean-square Lipschitz continuity assumptions as in~\cite{alacaoglu2024complexity}, that the objective and constraint functions have Lipschitz continuous Hessians, that the singular values of the constraint Jacobians be bounded away from zero, that batches of samples of size $\Theta(\epsilon^{-2})$ be drawn periodically, and that the step sizes and other parameters be set using Lipschitz constants and the target accuracy. For problems with stochastic equality constraints and bounds on the variables, single-loop methods that solve a quadratic optimization subproblem in each iteration are proposed in~\cite{shi2025adaptive}.  With variance-reduced estimates of all quantities, these require $\tilde\Ocal(\epsilon^{-3})$ stochastic objective gradient and constraint Jacobian evaluations and $\tilde\Ocal(\epsilon^{-5})$ stochastic constraint function evaluations, with high-probability guarantees.

When the objective function is the sum of a smooth nonconvex function defined by an expectation and a deterministic nonsmooth convex function, the augmented-Lagrangian-based methods in \cite{cui2025twophase,li2024stochastic} also give $\Ocal(\epsilon^{-5})$ sample complexity, in these cases with respect to measures of the second type.  These guarantees require mean-square Lipschitz continuity assumptions that involve all of the stochastic estimates, along with a constraint regularity condition that is similar to the one in~\cite{alacaoglu2024complexity}.  Without such a regularity condition, an $\Ocal(\epsilon^{-6})$ sample complexity is proved in~\cite{cui2025twophase} for finding a point that is approximately stationary in a weaker sense, where the requirement of approximate feasibility is replaced by one of approximate stationarity with respect to a measure of constraint violation.  As observed in \cite{alacaoglu2024complexity,cui2025twophase,li2024stochastic}, since these methods allow the variables to be restricted to a simple closed convex set, an inequality constraint can be handled by introducing a slack variable that is restricted to be nonnegative.  Hence, the guarantees for these methods extend to problems with inequality constraints as long as the required assumptions hold for the reformulated problem; see~\cite{yang2026single} for a discussion of the limitations of such reformulations.

For problems whose constraints are only inequalities (i.e., $\Ecal=\emptyset$ and $\Ical=[m]$), efforts have been devoted primarily to nonsmooth but weakly convex problems, that is, nonsmooth problems where both the objective and constraint functions have bounded lower curvature.  Since any function with a Lipschitz continuous gradient is weakly convex, this work covers smooth problems as well.  The methods in \cite{boob2023stochastic,huang2023oracle,liu2026spider,ma2020quadratically,yang2026single} use different types of algorithms. All of their guarantees are with respect to measures of the third type.  The double-loop methods in \cite{boob2023stochastic,ma2020quadratically} give $\Ocal(\epsilon^{-6})$ and $\tilde\Ocal(\epsilon^{-6})$ sample complexity, respectively, where the former requires a strong feasibility condition and the latter requires a nearly feasible initial point and gives a guarantee that holds with high probability.  Both of these methods also require a bound on the lower curvature of the functions.  The single-loop switching subgradient method in~\cite{huang2023oracle} requires $\Ocal(\epsilon^{-4})$ stochastic subgradient evaluations. However, when only estimates of the constraint function values are available, it requires a batch of samples of size $\Omega(\epsilon^{-4})$ in every iteration, which leads to an $\tilde\Ocal(\epsilon^{-8})$ sample complexity overall. More recently, the single-loop methods in \cite{liu2026spider,yang2026single} have been built upon exact penalty functions with a constant penalty parameter.  As in the algorithm that we propose, these methods employ a variance-reduction technique for the constraint function estimates only, and they require mean-square Lipschitz continuity only of the constraint functions.  The method in~\cite{liu2026spider} requires $\Ocal(\epsilon^{-4})$ stochastic subgradient evaluations and $\Ocal(\epsilon^{-6})$ stochastic constraint function evaluations, where each iteration draws a batch of samples of size $\Theta(\epsilon^{-2})$ and, periodically, one of size $\Theta(\epsilon^{-4})$.  The method in~\cite{yang2026single} gives $\Ocal(\epsilon^{-6})$ sample complexity with a constant number of samples per iteration, where the stationarity requirement is guaranteed in expectation and the feasibility and complementarity requirements are guaranteed with high probability.  For both methods, the penalty parameter needs to exceed a threshold that depends on a constraint-qualification constant, and other parameters depend on the target accuracy.

For smooth nonconvex problems with inequality constraints, a stochastic approximation method based on sequential convex approximations is proposed in~\cite{facchinei2023stochastic}, for which almost-sure convergence is proved, although no sample complexity bound is given.  The only sample complexity bound known to us for a method that is designed for this setting is one in~\cite{li2024retention}.  Their single-loop method, which is designed for a model development problem with a specific objective structure, employs the same quadratic penalty function that we employ, although with a constant penalty parameter that is proportional to $\epsilon^{-1}$ and with moving-average estimates of the constraint function values.  The method requires a feasible initial point and gives an $\Ocal(\epsilon^{-7})$ sample complexity with respect to a measure of the first type.  This bound is proved under a constraint regularity condition of the same form as the one that we employ (see Assumption~\ref{ass.eq.licq} later on) and without mean-square Lipschitz continuity.

The single-loop methods mentioned above that are most closely related to the algorithm that we propose are compared with it in Table~\ref{tab.comparison}.  In this context, our contribution is two-fold.  First, in terms of practical implementation, our algorithm handles equality and inequality constraints together, works with an arbitrary initial point, and employs parameter sequences that do not depend on a target accuracy (so a run can simply be continued in order to obtain a more accurate solution).  It also has cheap per-iteration computation and memory costs.  In particular, each iteration requires function evaluations for only three samples, in contrast to the methods in \cite{cui2025exact,cui2026fletcher,huang2023oracle,li2024stochastic,liu2026spider,shen2025sequential}, which require function evaluations for batches of samples of sizes that increase as $\epsilon$ decreases.  Second, in terms of theory, the sample complexity of our proposed algorithm for smooth problems improves upon that of the method in~\cite{li2024retention} (which, however, requires no mean-square Lipschitz continuity assumption), and it matches, up to a logarithmic factor, the $\Ocal(\epsilon^{-6})$ sample complexity of the method in~\cite{yang2026single} for weakly convex problems, with a guarantee that is stated directly in terms of the point that is produced rather than a nearby point.  Our sample complexity is worse than those of the methods in \cite{alacaoglu2024complexity,cui2025exact,cui2025twophase,li2024stochastic,shi2025adaptive} by a factor of $\epsilon^{-1}$, and worse than that of the method in~\cite{cui2026fletcher} by a factor of $\epsilon^{-3}$. However, ours is obtained under a mean-square Lipschitz continuity assumption for the stochastic constraint values only.  Moreover, beyond a guarantee for a randomly selected iterate, as is provided for the other methods based on the quadratic penalty function in \cite{alacaoglu2024complexity,li2024retention}, we prove that the expected constraint violation vanishes over the entire sequence of iterates and that the corresponding Lagrange multiplier estimates remain bounded in expectation.

\begin{table}[ht]
  \caption{Comparison of our algorithm with the most closely related single-loop methods.  Column ``MSL'' lists the quantities assumed to be mean-square Lipschitz continuous.  Column ``measure'' indicates whether the sample complexity is with respect to (I) the first moment of a KKT residual at a generated point, (II) the second moment of such a residual, or (III) the distance to a point at which a KKT residual is small.  Column ``needs $\epsilon$'' indicates whether any parameter of the method (e.g., a step size, penalty parameter, or batch size) is set using the target accuracy, in which case the accuracy must be chosen before a run and the guarantee pertains to that accuracy only.  The methods in \cite{alacaoglu2024complexity,liu2026spider} also allow the variables to be restricted to a closed convex set.  For the method in \cite{cui2026fletcher}, which also requires Lipschitz continuous Hessians, the sample complexity holds in expectation and the number of samples per iteration is an average, with $\Theta(\epsilon^{-2})$ samples drawn periodically.  The bound for \cite{shen2025sequential} holds conditioned on an event concerning the penalty parameter behavior.  The method in \cite{liu2026spider} periodically draws $\Theta(\epsilon^{-4})$ samples in an iteration.}
  \label{tab.comparison}
  \centering
  \footnotesize
    \setlength{\tabcolsep}{3.6pt}
  \begin{tabular}{@{}cllllllll@{}}
    \hline
    & constraints & functions & MSL & \begin{tabular}[c]{@{}l@{}}samples per\\ iteration\end{tabular} & \begin{tabular}[c]{@{}l@{}}initial\\ point\end{tabular} & \begin{tabular}[c]{@{}l@{}}needs\\ $\epsilon$\end{tabular} & measure & \begin{tabular}[c]{@{}l@{}}sample\\ complexity\end{tabular} \\
    \hline
    \cite{alacaoglu2024complexity} & $=$ & smooth & $\nabla\fbar$, $\cbar$, $\nabla\cbar$ & $\Ocal(1)$ & any & no & I & $\tilde\Ocal(\epsilon^{-5})$ \\
    \cite{cui2026fletcher} & $=$ & smooth & $\nabla\fbar$, $\cbar$, $\nabla\cbar$ & $\Theta(\epsilon^{-1})$ & any & yes & I & $\Ocal(\epsilon^{-3})$ \\
    \cite{shen2025sequential} & $=$ & smooth & none & $\Theta(\epsilon^{-4})$ & any & yes & II & $\Ocal(\epsilon^{-6})$ \\
    \cite{li2024retention} & $\leq$ & smooth & none & $\Ocal(1)$ & feasible & yes & I & $\Ocal(\epsilon^{-7})$ \\
    \cite{liu2026spider} & $\leq$ & weakly convex & $\cbar$ & $\Theta(\epsilon^{-2})$ & any & yes & III & $\Ocal(\epsilon^{-6})$ \\
    \cite{yang2026single} & $\leq$ & weakly convex & $\cbar$ & $\Ocal(1)$ & any & yes & III & $\Ocal(\epsilon^{-6})$ \\
    \hline
    Ours & $=$ and $\leq$ & smooth & $\cbar$ & $\Ocal(1)$ & any & no & I & $\tilde\Ocal(\epsilon^{-6})$ \\
    \hline
  \end{tabular}
\end{table}

%************
% Subsection
%************
\subsection{Notation}\label{sec.notation}

Throughout the paper, including in the preceding subsections, we use $\N{}$ to denote the set of positive integers, $\R{}$ to denote the set of real numbers, and, for any $m \in \N{}$, we use $[m] := \{1,\dots,m\}$.  For any $(m,n) \in \N{} \times \N{}$, we use $\R{n}$ to denote the set of $n$-dimensional real vectors and $\R{n \times m}$ to denote the set of $n$-by-$m$ real matrices.  We define $\R{}_{>0} := \{x \in \R{} : x > 0\}$ and define $\R{}_{\geq 0}$ in a similar manner.  For any $v \in \R{m}$ and $j \in [m]$, we use $[v]_j$ to denote the $j$th element of $v$, although when a vector or vector-valued function is denoted by a single letter we may write its $j$th element with a subscript only, as in $y_j$ and $c_j$.  We use $|\cdot|$ to denote the absolute value of a real number, and we use $\|\cdot\|$ to denote the Euclidean norm of a vector and the induced Euclidean norm (i.e., spectral norm) of a matrix.

Our proposed algorithm draws samples of the random variables $\xi^f$ and $\xi^c$.  In particular, for any $k \in \N{}$, the search direction in iteration $k$ is computed using a sample $\xi_k^f$ of $\xi^f$ to approximate the objective gradient along with samples $\xi_k^c$ and $\xi_k^J$ of $\xi^c$ to approximate the constraint function and constraint Jacobian, respectively.  We use $\Scal_k := (\xi_k^f,\xi_k^c,\xi_k^J)$ to denote this tuple of samples, which we refer to as the samples with index $k$, and use $[\Scal_k] := \cup_{l=1}^k \Scal_l$ to denote all samples with index up to and including $k$.  (As seen in \S\ref{sec.algorithm}, the sample $\xi_k^c$ is drawn prior to iteration $k$.)

We use order notation for quantities that depend on a tolerance $\epsilon \in \R{}_{>0}$, such as sample complexity bounds and numbers of samples drawn in an iteration of an algorithm. In each such setting, the notation is used to describe behavior as $\epsilon \to 0$.  Specifically, given functions $\mu : \R{}_{>0} \to \R{}_{\geq 0}$ and $\nu : \R{}_{>0} \to \R{}_{\geq 0}$, we say that $\mu(\epsilon) = \Ocal(\nu(\epsilon))$ if and only if there exists a pair $(\bar\epsilon,\gamma) \in (0,1) \times \R{}_{>0}$ such that $\mu(\epsilon) \leq \gamma \nu(\epsilon)$ for all $\epsilon \in (0,\bar\epsilon]$.  Similarly, we say that $\mu(\epsilon) = \Omega(\nu(\epsilon))$ if and only if there exists such a pair with $\mu(\epsilon) \geq \gamma \nu(\epsilon)$ for all $\epsilon \in (0,\bar\epsilon]$, and we say that $\mu(\epsilon) = \Theta(\nu(\epsilon))$ if and only if both $\mu(\epsilon) = \Ocal(\nu(\epsilon))$ and $\mu(\epsilon) = \Omega(\nu(\epsilon))$.  Finally, we say that $\mu(\epsilon) = \tilde\Ocal(\nu(\epsilon))$ if and only if there exists $p \in \R{}_{\geq 0}$ such that $\mu(\epsilon) = \Ocal(\nu(\epsilon) (\ln(\epsilon^{-1}))^p)$, i.e., if and only if $\mu(\epsilon) = \Ocal(\nu(\epsilon))$ up to a factor that is polynomial in $\ln(\epsilon^{-1})$.

%*********
% Section
%*********
\section{Algorithm}\label{sec.algorithm}

Our proposed algorithm is a stochastic-gradient-type method that is built upon a merit function for problem~\eqref{prob.main} that is defined by the classical quadratic penalty function, where the penalty parameter increases as the algorithm proceeds and the constraint function values are estimated recursively.  In this section, we describe the algorithm in terms of the quantities that are computed in a single run, i.e., in terms of a realization of the stochastic process that the algorithm defines.  This stochastic process is introduced formally for the purposes of our analysis in \S\ref{sec.analysis}.

Given a penalty parameter $\rho \in \R{}_{>0}$, our merit function for problem~\eqref{prob.main} is the classical quadratic penalty function $\phi(\cdot,\rho) : \R{n} \to \R{}$ defined by
\bequation\label{eq.merit}
  \phi(x,\rho) = f(x) + \thalf \rho \|\Pcal(c(x))\|^2.
\eequation
Since the function $t \mapsto \max\{0,t\}^2$ is continuously differentiable over $\R{}$ with derivative $t \mapsto 2\max\{0,t\}$, it follows that $\phi(\cdot,\rho)$ is continuously differentiable with
\bequation\label{eq.merit_gradient}
  \nabla_x \phi(x,\rho) = \nabla f(x) + \rho \nabla c(x) \Pcal(c(x))\ \ \text{for all}\ \ x \in \R{n}.
\eequation
Observe that, with $y = \rho \Pcal(c(x))$, one finds that $y_\Ical \geq 0$ and that the right-hand side of \eqref{eq.merit_gradient} is $\nabla f(x) + \nabla c(x) y$, which is the vector whose norm appears in \eqref{eq.stationary}.  In this manner, the gradient of the merit function offers a measure of stationarity for problem~\eqref{prob.main} in which $\rho \Pcal(c(x))$ plays the role of a Lagrange multiplier estimate.

In each iteration $k \in \N{}$, the algorithm computes a stochastic estimate of the gradient of $\phi(\cdot,\rho_k)$ at the current iterate $x_k \in \R{n}$, where $\rho_k \in \R{}_{>0}$ is the current penalty parameter value.  For this purpose, it employs three samples that are drawn independently, namely, a realization $\xi_k^f$ of $\xi^f$ along with realizations $\xi_k^c$ and $\xi_k^J$ of~$\xi^c$, the former for the constraint value and the latter for the constraint Jacobian.  A direct approach would be to replace $\nabla f(x_k)$, $c(x_k)$, and $\nabla c(x_k)$ in \eqref{eq.merit_gradient} by $\nabla \fbar(x_k,\xi_k^f)$, $\cbar(x_k,\xi_k^c)$, and $\nabla \cbar(x_k,\xi_k^J)$, respectively.  However, as discussed in \S\ref{sec.introduction}, the error in the second of these estimates is the one that most needs to be controlled, since it is magnified by the penalty parameter value, the sequence of which needs to increase without bound over a run of the algorithm.  (The error in the third estimate is multiplied by $\rho_k \Pcal(c(x_k))$, a Lagrange multiplier estimate that we show remains bounded in expectation.)  Therefore, in place of $\cbar(x_k,\xi_k^c)$, the algorithm employs an estimate $\chat_k \in \R{m}$ of $c(x_k)$ that is computed recursively.  Specifically, with $\chat_1 = \cbar(x_1,\xi_1^c)$ and an averaging weight $\omega_k \in (0,1]$ for all $k \in \N{}$, the algorithm sets
\bequation\label{eq.chat}
  \baligned
    \chat_{k+1} &= \cbar(x_{k+1},\xi_{k+1}^c) + (1 - \omega_k) (\chat_k - \cbar(x_k,\xi_{k+1}^c)) \\
    &= \omega_k\cbar(x_{k+1},\xi_{k+1}^c) + (1 - \omega_k)(\chat_k + \cbar(x_{k+1},\xi_{k+1}^c) - \cbar(x_k,\xi_{k+1}^c)).
  \ealigned
\eequation
That is, $\chat_{k+1}$ is a weighted average, with weights $\omega_k$ and $1-\omega_k$, respectively, of the estimate $\cbar(x_{k+1},\xi_{k+1}^c)$ from the newly drawn sample and the prior estimate $\chat_k$ after it has been corrected by $\cbar(x_{k+1},\xi_{k+1}^c) - \cbar(x_k,\xi_{k+1}^c)$, i.e., by the change in the stochastic constraint function between consecutive iterates for the newly drawn sample.  An estimate of this type is employed for objective gradients in~\cite{cutkosky2019storm} and in the context of stochastic compositional optimization in~\cite{chen2021solving}.  Its benefit is that, when consecutive iterates are close, the error in $\chat_{k+1}$ can be significantly smaller than that in $\cbar(x_{k+1},\xi_{k+1}^c)$.  Its cost is that the stochastic constraint function needs to be evaluated at two points for each sample, which typically can come at reasonable computational expense.

With the estimate $\chat_k$ in hand, the algorithm computes the search direction
\bequation\label{eq.d}
  d_k = \nabla \fbar(x_k,\xi_k^f) + \rho_k \nabla \cbar(x_k,\xi_k^J) \Pcal(\chat_k)
\eequation
and sets $x_{k+1} = x_k - \eta_k d_k$, where $\eta_k \in \R{}_{>0}$ is a step size.  We emphasize that the objective gradient and constraint Jacobian estimates in \eqref{eq.d} are employed as they are obtained, i.e., without any variance-reduction technique being applied to them.

The step-size, penalty-parameter, and averaging-weight sequences that are employed by the algorithm are prescribed for any run of the algorithm.  Specifically, given initial values $(\eta_1,\rho_1,\omega_1) \in \R{}_{>0} \times \R{}_{>0} \times (0,1]$, the algorithm employs
\bequation\label{eq.sequences}
  \eta_k = \eta_1 k^{-2/3},\ \ \rho_k = \rho_1 k^{1/6},\ \ \text{and}\ \ \omega_k = \omega_1 k^{-2/3}\ \ \text{for all}\ \ k \in \N{}.
\eequation
Hence, the step sizes and averaging weights vanish, the penalty parameters diverge, and the products of the step sizes and penalty parameters vanish.  The exponents in~\eqref{eq.sequences} are motivated by our analysis; in particular, they are the ones that balance the terms in our complexity bound, as discussed at the end of \S\ref{sec.complexity}.  We emphasize that the sequences in \eqref{eq.sequences} depend on neither a target accuracy nor a limit on the number of iterations, and that our analysis does not require the initial values to be chosen based on knowledge of any problem-dependent constant.

Our algorithm is stated as Algorithm~\ref{alg.pmse}.  Given an iteration limit $K \in \N{}$, it computes the iterates $\{x_1,\dots,x_K\}$, then returns one of them that is selected uniformly at random, where this selection is made independently of the samples that have been drawn during the run of the algorithm. Our complexity guarantees in \S\ref{sec.analysis} pertain to the point that is selected, although our bound on the expected constraint violation holds at every iterate.  Each iteration requires three samples, with which the stochastic objective gradient and constraint Jacobian are each evaluated once and the stochastic constraint function is evaluated twice.  No linear system or other subproblem needs to be solved.  Indeed, beyond these evaluations, the cost of an iteration is that of a matrix-vector product and a few vector operations.  Finally, since the sequences in~\eqref{eq.sequences} do not depend on $K$, a run of the algorithm can be continued with a larger iteration limit without any change to the iterates that have been computed.

\begin{algorithm}[ht]
  \caption{Stochastic Quadratic Penalty Method}
  \label{alg.pmse}
  \begin{algorithmic}[1]
    \Require $x_1 \in \R{n}$, $K \in \N{}$, and $(\eta_1,\rho_1,\omega_1) \in \R{}_{>0} \times \R{}_{>0} \times (0,1]$, which in turn defines the sequence $\{(\eta_k,\rho_k,\omega_k)\}$ by \eqref{eq.sequences}
    \State draw a realization $\xi_1^c$ of $\xi^c$ and set $\chat_1 \gets \cbar(x_1,\xi_1^c)$
    \For{$k = 1,\dots,K-1$}
      \State draw realizations $\xi_k^f$ of $\xi^f$ and $\xi_k^J$ of $\xi^c$
      \State set $d_k \gets \nabla \fbar(x_k,\xi_k^f) + \rho_k \nabla \cbar(x_k,\xi_k^J) \Pcal(\chat_k)$
      \State set $x_{k+1} \gets x_k - \eta_k d_k$
      \State draw a realization $\xi_{k+1}^c$ of $\xi^c$ and set $\chat_{k+1}$ by \eqref{eq.chat}
    \EndFor
    \State \Return $x_{\khat}$, where $\khat$ has been drawn uniformly at random from $\{1,\dots,K\}$
  \end{algorithmic}
\end{algorithm}

%*********
% Section
%*********
\section{Analysis}\label{sec.analysis}

We analyze the behavior of Algorithm~\ref{alg.pmse} in this section.  We begin by describing the algorithm as a stochastic process and stating the assumptions under which our analysis is performed.  We then prove preliminary results about the quantities that are computed in each iteration, prove bounds on the errors in the constraint function estimates and on the constraint violations that hold over all iterations, and finally prove our worst-case sample complexity result.

%************
% Subsection
%************
\subsection{Stochastic Process and Assumptions}\label{sec.assumptions}

For the sake of formality, we refer henceforth to the stochastic process that is generated by Algorithm~\ref{alg.pmse}.  Since the computations in an iteration do not depend on the iteration limit~$K$, we consider this process to be defined for all $k \in \N{}$, as if there were no iteration limit.  Specifically, using capital letters to denote random variables, the stochastic process is
\bequationNN
  \{(X_k,\Chat_k,D_k)\}_{k \in \N{}},
\eequationNN
where, for all $k \in \N{}$, the iterate is $X_k$, the constraint function estimate is $\Chat_k$, and the search direction is $D_k$.  A realization of this process is $\{(x_k,\chat_k,d_k)\}_{k \in \N{}}$, as in Algorithm~\ref{alg.pmse}.  The initial point is prescribed, so $X_1 = x_1$.  The remaining elements of the process are determined by the samples $\{\Scal_k\}_{k \in \N{}} = \{(\xi_k^f,\xi_k^c,\xi_k^J)\}_{k \in \N{}}$.  In the context of our analysis, these samples are random variables, although for simplicity we use the same notation for them as for their realizations in Algorithm~\ref{alg.pmse}.  Consistent with our description in \S\ref{sec.algorithm}, the samples are drawn such that the random variables in $\{\xi_k^f\}_{k \in \N{}} \cup \{\xi_k^c\}_{k \in \N{}} \cup \{\xi_k^J\}_{k \in \N{}}$ are mutually independent, where, for all $k \in \N{}$, the distribution of $\xi_k^f$ is that of $\xi^f$ and the distributions of $\xi_k^c$ and $\xi_k^J$ are that of $\xi^c$.

Let $\Fcal_1$ denote the $\sigma$-algebra defined by the initial conditions of the algorithm (i.e., initial point $X_1 = x_1$ and input parameters) and, for all $k \in \N{}$ with $k \geq 2$, let $\Fcal_k$ denote the $\sigma$-algebra defined by the initial conditions and the samples $[\Scal_{k-1}]$, so that $\{\Fcal_k\}_{k \in \N{}}$ is a filtration.  Observe that, for all $k \in \N{}$, the iterate $X_k$ is $\Fcal_k$-measurable and the samples in $\Scal_k$ are independent of~$\Fcal_k$, whereas $\Chat_k$ and $D_k$, which depend on these samples, are $\Fcal_{k+1}$-measurable.  We use $\E[\cdot]$ to denote expectation taken with respect to the joint distribution of all of the random variables in the stochastic process and, for all $k \in \N{}$, we use $\E_k[\cdot] := \E[\cdot | \Fcal_k]$ to denote conditional expectation given $\Fcal_k$.

Our analysis involves two additional random quantities.  First, for a given iteration limit $K \in \N{}$, the point that is returned by the algorithm is $X_{\Khat}$, where the random index $\Khat$ (a realization of which is $\khat$) is uniformly distributed over $\{1,\dots,K\}$ and is independent of the samples.  Second, for all $k \in \N{}$, we define the Lagrange multiplier estimate $Y_k := \rho_k \Pcal(c(X_k))$; recall the discussion following \eqref{eq.merit_gradient}.  These estimates are employed in our analysis, although they are not computed by the algorithm.

We make the following assumptions throughout our analysis.  The first concerns the functions that define problem~\eqref{prob.main} along with their derivatives.

\begin{assumption}\label{ass.functions}
  Let $\Xcal \subseteq \R{n}$ be an open convex set that contains $\{X_k\}_{k \in \N{}}$ in all realizations of the stochastic process generated by Algorithm~\ref{alg.pmse}.  The objective function $f : \R{n} \to \R{}$ is continuously differentiable and, over $\Xcal$, it is bounded below by $f_{\inf} \in \R{}$ and its gradient function $\nabla f : \R{n} \to \R{n}$ is both Lipschitz continuous with constant $L_{\nabla f} \in \R{}_{>0}$ and bounded in norm by $\kappa_{\nabla f} \in \R{}_{>0}$.  The constraint function $c : \R{n} \to \R{m}$ is continuously differentiable and, over $\Xcal$, it is bounded in norm by $\kappa_c \in \R{}_{>0}$ and the function $\nabla c : \R{n} \to \R{n \times m}$ is Lipschitz continuous with constant $L_{\nabla c} \in \R{}_{>0}$.  Here, the constants for Lipschitz continuity are defined with respect to the Euclidean norm for vectors and the spectral norm for matrices.
\end{assumption}

Assumptions of this type are common in the literature on stochastic algorithms for solving constrained optimization problems; see, e.g., \cite{cui2025exact}.  The constants in Assumption~\ref{ass.functions} do not need to be known in order to run the algorithm.  We emphasize that the assumption pertains to the open convex set $\Xcal$ rather than to all of $\R{n}$.  This is important since, e.g., a nonconstant affine constraint function is not bounded over $\R{n}$; see also Remark~\ref{rem.set} below.  A bound on $\nabla c$ over $\Xcal$ is not included in Assumption~\ref{ass.functions} since, as we show in the next subsection, such a bound is implied by our assumption on the stochastic constraint functions that is stated below.  Throughout the remainder of the paper, as in Assumption~\ref{ass.functions}, when we refer to Lipschitz continuity of a vector- or matrix-valued function, the constant is defined for the Euclidean/spectral norm.

Our second assumption is a regularity condition for the constraints.

\begin{assumption}\label{ass.eq.licq}
  With $\Xcal$ from Assumption~\ref{ass.functions}, there exists $\sigma_{\nabla c} \in \R{}_{>0}$ with
  \bequationNN
    \|\nabla c(x) \Pcal(c(x))\| \geq \sigma_{\nabla c} \|\Pcal(c(x))\|\ \ \text{for all}\ \ x \in \Xcal.
  \eequationNN
\end{assumption}

The vector $\nabla c(x) \Pcal(c(x))$ is the gradient at $x$ of the function $\thalf \|\Pcal(c(\cdot))\|^2$.  Hence, Assumption~\ref{ass.eq.licq} requires that the norm of the gradient of this measure of constraint violation is bounded below in proportion to the constraint violation itself.  In particular, it requires that no infeasible point in $\Xcal$ is stationary with respect to this measure.  If the problem has only equality constraints (i.e., $\Ical = \emptyset$), then Assumption~\ref{ass.eq.licq} holds if the singular values of $\nabla c(x)$ are bounded below by $\sigma_{\nabla c}$ for all $x \in \Xcal$, which is a constraint qualification that is common in the literature on stochastic SQP methods; see, e.g., \cite{shen2025sequential}.  Conditions of the same type as Assumption~\ref{ass.eq.licq} are employed in \cite{alacaoglu2024complexity,li2024retention,yang2026single}. More generally, a sufficient condition for Assumption~\ref{ass.eq.licq} can be stated in terms of the Mangasarian--Fromovitz constraint qualification (MFCQ).  Specifically, if $\Xcal$ is bounded, the MFCQ holds at all feasible points in the closure of $\Xcal$, and no infeasible point in the closure of $\Xcal$ is stationary with respect to $\thalf \|\Pcal(c(\cdot))\|^2$, then Assumption~\ref{ass.eq.licq} holds.  This follows from a compactness argument since, by Motzkin's theorem of the alternative, the MFCQ holds at a feasible point if and only if the gradients of the equality and active inequality constraints are positive-linearly independent, and since $[\Pcal(c(x))]_j \geq 0$ for all $j \in \Ical$.

The following remark clarifies the role of the set $\Xcal$.

\bremark\label{rem.set}
  Assumptions~\ref{ass.functions} and \ref{ass.eq.licq} cannot hold with $\Xcal = \R{n}$ unless every point in $\R{n}$ is feasible for problem~\eqref{prob.main}.  Indeed, suppose that they hold with $\Xcal = \R{n}$ and let $h := \thalf \|\Pcal(c(\cdot))\|^2$, the gradient function of which is $\nabla h = \nabla c(\cdot) \Pcal(c(\cdot))$.  Since $\nabla c$ is Lipschitz continuous and $c$ is bounded, the function $\nabla h$ is locally Lipschitz continuous and its norm grows at most linearly. Consequently, by standard results on ordinary differential equations, for any $x_0 \in \R{n}$ there exists $x : \R{}_{\geq 0} \to \R{n}$ with $x(0) = x_0$ and $\dot{x}(t) = \nabla h(x(t))$ for all $t \in \R{}_{\geq 0}$.  By Assumption~\ref{ass.eq.licq}, one finds that
  \bequationNN
    \tfrac{d}{dt} h(x(t)) = \|\nabla h(x(t))\|^2 \geq \sigma_{\nabla c}^2 \|\Pcal(c(x(t)))\|^2 = 2 \sigma_{\nabla c}^2 h(x(t)),
  \eequationNN
  which shows (as in Gr\"onwall's inequality) that $t \mapsto h(x(t)) e^{-2 \sigma_{\nabla c}^2 t}$ is nondecreasing over $\R{}_{\geq0}$, and hence that $h(x(t)) \geq h(x_0) e^{2 \sigma_{\nabla c}^2 t}$ for all $t \in \R{}_{\geq 0}$. Since $h$ is bounded above by $\thalf \kappa_c^2$, it follows that $h(x_0) = 0$, i.e., that $x_0$ is feasible.  Consequently, our analysis pertains to settings in which the iterates remain in a set $\Xcal$ that is a proper subset of $\R{n}$, e.g., a bounded set.  Since Algorithm~\ref{alg.pmse} does not enforce this, e.g., through projections, the requirement in Assumption~\ref{ass.functions} that $\Xcal$ contains the iterates in all realizations is an assumption about the behavior of the algorithm, not only about problem~\eqref{prob.main}.  For example, other than in the trivial case stated above, it cannot hold if the stochastic objective gradient at $x_1$ is Gaussian with a positive definite covariance matrix, since then $X_2$ can be any point in $\R{n}$.  In addition, the region that the iterates can reach, and hence the set $\Xcal$ and the constants in our assumptions, can depend on the initial values $(\eta_1,\rho_1,\omega_1)$.  An assumption of this type, namely, that the iterates remain in a set over which the problem functions and their derivatives satisfy the stated bounds, is common in analyses of stochastic algorithms for constrained optimization that do not involve projections, although it is admittedly somewhat restrictive.
\eremark

Our third assumption concerns the stochastic estimates that are employed.

\begin{assumption}\label{ass.estimates}
  With $\Xcal$ from Assumption~\ref{ass.functions}, the following hold.  First, the stochastic estimates are unbiased in the sense that, for all $x \in \Xcal$, one has
  \bequationNN
    \E^f[\nabla \fbar(x,\xi^f)] = \nabla f(x),\ \ \E^c[\cbar(x,\xi^c)] = c(x),\ \ \text{and}\ \ \E^c[\nabla \cbar(x,\xi^c)] = \nabla c(x).
  \eequationNN
  Second, there exists $(\delta_{\nabla f},\delta_c,\delta_{\nabla c}) \in \R{}_{>0} \times \R{}_{>0} \times \R{}_{>0}$ such that, for all $x \in \Xcal$,
  \bequationNN
    \baligned
      \E^f[\|\nabla \fbar(x,\xi^f) - \nabla f(x)\|^2] &\leq \delta_{\nabla f}^2, \\
      \E^c[\|\cbar(x,\xi^c) - c(x)\|^2] &\leq \delta_c^2, \\
      \text{and}\ \ \E^c[\|\nabla \cbar(x,\xi^c) - \nabla c(x)\|^2] &\leq \delta_{\nabla c}^2.
    \ealigned
  \eequationNN
  Third, there exists $L_{\cbar} \in \R{}_{>0}$ such that
  \bequationNN
    \E^c[\|\cbar(x,\xi^c) - \cbar(\tilde{x},\xi^c)\|^2] \leq L_{\cbar}^2 \|x - \tilde{x}\|^2\ \ \text{for all}\ \ (x,\tilde{x}) \in \Xcal \times \Xcal.
  \eequationNN
\end{assumption}

The first two parts of Assumption~\ref{ass.estimates}, namely, that the stochastic estimates are unbiased and have bounded variance, are standard in the literature on stochastic optimization.  The third part, namely, that the stochastic constraint function is Lipschitz continuous in a mean-square sense, is required due to our use of recursive constraint function estimates.  It holds, e.g., if there exists a function $\ell : \Xi^c \to \R{}_{\geq 0}$ with $\E^c[\ell(\xi^c)^2] \leq L_{\cbar}^2$ such that, for all $\xi^c \in \Xi^c$, the function $\cbar(\cdot,\xi^c)$ is Lipschitz continuous over $\Xcal$ with constant $\ell(\xi^c)$.  Assumptions of this type are standard in analyses of variance-reduction techniques that are based on recursive estimates; see, e.g., \cite{alacaoglu2024complexity,chen2021solving}.  We emphasize that no such assumption is made about the stochastic objective gradient or the stochastic constraint Jacobian.

%************
% Subsection
%************
\subsection{Preliminary Results}\label{sec.preliminary}

In this subsection, we prove preliminary results about the functions that define problem~\eqref{prob.main}, the stochastic estimates that are employed, and the search directions.  These results involve the constants
\bequationNN
  \kappa_{\nabla \cbar} := \delta_{\nabla c} + L_{\cbar}\ \ \text{and}\ \ L_{\|\Pcal \circ c\|^2} := 2 L_{\cbar}^2 + 2 \kappa_c L_{\nabla c}.
\eequationNN

Our first lemma states properties of the constraint and merit functions.

\blemma\label{lem.functions}
  The following hold.
  \begin{enumerate}
    \item[(a)] The function $\Pcal$ is Lipschitz continuous with constant 1 over $\R{m}$.
    \item[(b)] The constraint function $c$ is Lipschitz continuous with constant $L_{\cbar}$ over $\Xcal$ and, for all $x \in \Xcal$, one has $\|\nabla c(x)\| \leq L_{\cbar}$ and $\|\Pcal(c(x))\| \leq \kappa_c$.
    \item[(c)] The gradient of $\|\Pcal(c(\cdot))\|^2$, namely, $2 \nabla c(\cdot) \Pcal(c(\cdot))$, is Lipschitz continuous with constant $L_{\|\Pcal \circ c\|^2}$ over $\Xcal$.
    \item[(d)] For all $\rho \in \R{}_{>0}$, the function $\nabla_x \phi(\cdot,\rho)$ is Lipschitz continuous with constant $L_{\nabla f} + \thalf \rho L_{\|\Pcal \circ c\|^2}$ over $\Xcal$.
    \item[(e)] For all $\rho \in \R{}_{>0}$ and $x \in \Xcal$, one has
    \bequationNN
      \|\nabla_x \phi(x,\rho)\|^2 \leq 2 \kappa_{\nabla f}^2 + 2 L_{\cbar}^2 \rho^2 \|\Pcal(c(x))\|^2.
    \eequationNN
  \end{enumerate}
\elemma
\bproof
  For part (a), consider arbitrary $(v,\tilde{v}) \in \R{m} \times \R{m}$.  By \eqref{eq.P}, one has
  \bequationNN
    \|\Pcal(v) - \Pcal(\tilde{v})\|^2 = \sum_{i \in \Ecal} ([v]_i - [\tilde{v}]_i)^2 + \sum_{j \in \Ical} (\max\{0,[v]_j\} - \max\{0,[\tilde{v}]_j\})^2,
  \eequationNN
  where each term in the latter sum is at most $([v]_j - [\tilde{v}]_j)^2$ since $\max\{0,t\} = \thalf (t + |t|)$ for all $t \in \R{}$ and $\big| |a| - |b| \big| \leq |a - b|$ for all $(a,b) \in \R{} \times \R{}$.  Hence, $\|\Pcal(v) - \Pcal(\tilde{v})\|^2 \leq \|v - \tilde{v}\|^2$.

  For part (b), consider arbitrary $(x,\tilde{x}) \in \Xcal \times \Xcal$.  By Assumption~\ref{ass.estimates}, convexity of the squared Euclidean norm, and Jensen's inequality, one has
  \begin{align*}
    \|c(x) - c(\tilde{x})\|^2
    &= \|\E^c[\cbar(x,\xi^c) - \cbar(\tilde{x},\xi^c)]\|^2 \\
    &\leq \E^c[\|\cbar(x,\xi^c) - \cbar(\tilde{x},\xi^c)\|^2] \leq L_{\cbar}^2 \|x - \tilde{x}\|^2,
  \end{align*}
  which shows that $c$ is Lipschitz continuous with constant $L_{\cbar}$ over $\Xcal$.  Since $c$ is continuously differentiable and $\Xcal$ is open, it follows that $\|\nabla c(x)\| \leq L_{\cbar}$ for all $x \in \Xcal$.  In addition, by part (a), the fact that $\Pcal(0) = 0$, and Assumption~\ref{ass.functions}, one has for all $x \in \Xcal$ that $\|\Pcal(c(x))\| = \|\Pcal(c(x)) - \Pcal(0)\| \leq \|c(x)\| \leq \kappa_c$.

  For part (c), recall that the gradient of $\|\Pcal(c(\cdot))\|^2$ is $2 \nabla c(\cdot) \Pcal(c(\cdot))$.  For any $(x,\tilde{x}) \in \Xcal \times \Xcal$, by adding and subtracting a term, the triangle inequality, submultiplicativity of the spectral norm, parts (a) and (b), and Assumption~\ref{ass.functions}, one has
  \begin{align*}
    &\ 2 \|\nabla c(x) \Pcal(c(x)) - \nabla c(\tilde{x}) \Pcal(c(\tilde{x}))\| \\
    =&\ 2 \|\nabla c(x) (\Pcal(c(x)) - \Pcal(c(\tilde{x}))) + (\nabla c(x) - \nabla c(\tilde{x})) \Pcal(c(\tilde{x}))\| \\
    \leq&\ 2 \|\nabla c(x)\| \|\Pcal(c(x)) - \Pcal(c(\tilde{x}))\| + 2 \|\nabla c(x) - \nabla c(\tilde{x})\| \|\Pcal(c(\tilde{x}))\| \\
    \leq&\ 2 L_{\cbar} \|c(x) - c(\tilde{x})\| + 2 L_{\nabla c} \kappa_c \|x - \tilde{x}\| \\
    \leq&\ (2 L_{\cbar}^2 + 2 \kappa_c L_{\nabla c}) \|x - \tilde{x}\| = L_{\|\Pcal \circ c\|^2} \|x - \tilde{x}\|.
  \end{align*}

  Part (d) follows from \eqref{eq.merit_gradient}, Assumption~\ref{ass.functions}, and part (c), which together show that $\nabla_x \phi(\cdot,\rho)$ is Lipschitz continuous with constant $L_{\nabla f} + \thalf \rho L_{\|\Pcal \circ c\|^2}$ over $\Xcal$.
  
  Finally, for part (e), it follows from \eqref{eq.merit_gradient}, the fact that $\|u + v\|^2 \leq 2 \|u\|^2 + 2 \|v\|^2$ for all $(u,v) \in \R{n} \times \R{n}$, submultiplicativity of the spectral norm, Assumption~\ref{ass.functions}, and part (b) that, for all $\rho \in \R{}_{>0}$ and $x \in \Xcal$, one has
  \bequationNN
    \|\nabla_x \phi(x,\rho)\|^2 \leq 2 \|\nabla f(x)\|^2 + 2 \rho^2 \|\nabla c(x)\|^2 \|\Pcal(c(x))\|^2 \leq 2 \kappa_{\nabla f}^2 + 2 L_{\cbar}^2 \rho^2 \|\Pcal(c(x))\|^2.
  \eequationNN
  
  Having proved each part, the proof of the entire lemma is complete.
\eproof

Our second lemma states properties of the stochastic estimates that are employed.  These follow from Assumption~\ref{ass.estimates} and the manner in which the samples are drawn.

\blemma\label{lem.estimates}
  For all $k \in \N{}$, the following hold.
  \begin{enumerate}
    \item[(a)] The stochastic objective gradient satisfies
    \bequationNN
      \E_k[\nabla \fbar(X_k,\xi_k^f)] = \nabla f(X_k)\ \ \text{and}\ \ \E_k[\|\nabla \fbar(X_k,\xi_k^f) - \nabla f(X_k)\|^2] \leq \delta_{\nabla f}^2.
    \eequationNN
    \item[(b)] The stochastic constraint Jacobian satisfies
    \begin{align*}
      \E_k[\nabla \cbar(X_k,\xi_k^J)] &= \nabla c(X_k), \\
        \E_k[\|\nabla \cbar(X_k,\xi_k^J) - \nabla c(X_k)\|^2] &\leq \delta_{\nabla c}^2, \\
        \text{and}\ \ \E_k[\|\nabla \cbar(X_k,\xi_k^J)\|^2] &\leq \kappa_{\nabla \cbar}^2.
    \end{align*}
    \item[(c)] The stochastic constraint function satisfies
    \begin{align*}
      \E_{k+1}[\cbar(X_k,\xi_{k+1}^c)] &= c(X_k), \\
        \E_{k+1}[\cbar(X_{k+1},\xi_{k+1}^c)] &= c(X_{k+1}), \\
        \E_{k+1}[\|\cbar(X_k,\xi_{k+1}^c) - c(X_k)\|^2] &\leq \delta_c^2, \\
        \text{and}\ \ \E_{k+1}[\|\cbar(X_{k+1},\xi_{k+1}^c) - \cbar(X_k,\xi_{k+1}^c)\|^2] &\leq L_{\cbar}^2 \|X_{k+1} - X_k\|^2.
    \end{align*}
    \item[(d)] Conditioned on $\Fcal_k$, the random variables $\nabla \fbar(X_k,\xi_k^f)$, $\nabla \cbar(X_k,\xi_k^J)$, and $\Chat_k$ are mutually independent.
  \end{enumerate}
\elemma
\bproof
  Consider arbitrary $k \in \N{}$.  The iterate $X_k$ is $\Fcal_k$-measurable and, by Assumption~\ref{ass.functions}, it is contained in $\Xcal$, whereas $\xi_k^f$ and $\xi_k^J$ are independent of $\Fcal_k$ having the distributions of $\xi^f$ and $\xi^c$, respectively.  Hence, part (a) and the first two properties in part (b) follow from Assumption~\ref{ass.estimates}.  The third follows from the triangle and Jensen's inequalities, the second property in part (b), and Lemma~\ref{lem.functions}(b), since
  \begin{align*}
    \E_k[\|\nabla \cbar(X_k,\xi_k^J)\|^2]
    \leq&\ \E_k[(\|\nabla \cbar(X_k,\xi_k^J) - \nabla c(X_k)\| + \|\nabla c(X_k)\|)^2] \\
    =&\ \E_k[\|\nabla \cbar(X_k,\xi_k^J) - \nabla c(X_k)\|^2] + \|\nabla c(X_k)\|^2 \\
    &\ + 2 \|\nabla c(X_k)\| \E_k[\|\nabla \cbar(X_k,\xi_k^J) - \nabla c(X_k)\|] \\
    \leq&\ \delta_{\nabla c}^2 + L_{\cbar}^2 + 2 L_{\cbar} \delta_{\nabla c} = \kappa_{\nabla \cbar}^2.
  \end{align*}
  Similarly, $X_k$ and $X_{k+1}$ are $\Fcal_{k+1}$-measurable and contained in $\Xcal$, whereas $\xi_{k+1}^c$ is independent of $\Fcal_{k+1}$ with the distribution of $\xi^c$, so part (c) follows from Assumption~\ref{ass.estimates}.  For part (d), observe that $\nabla \fbar(X_k,\xi_k^f)$ is determined by $X_k$ and $\xi_k^f$, that $\nabla \cbar(X_k,\xi_k^J)$ is determined by $X_k$ and $\xi_k^J$, and that, by \eqref{eq.chat}, $\Chat_k$ is determined by $\xi_k^c$ along with, if $k \geq 2$, $X_k$, $X_{k-1}$, and $\Chat_{k-1}$.  Since $X_k$, $X_{k-1}$, and $\Chat_{k-1}$ are $\Fcal_k$-measurable while $\xi_k^f$, $\xi_k^J$, and $\xi_k^c$ are mutually independent and independent of $\Fcal_k$, part (d) follows.
\eproof

Our third lemma states properties of the search directions.  The first shows that the only source of bias in a search direction, as an estimate of the gradient of the merit function, is the error in the corresponding constraint function estimate.  The second is a bound on the second moment of a search direction.

\blemma\label{lem.direction}
  For all $k \in \N{}$, if $\E[\|\Chat_k - c(X_k)\|^2]$ is finite, then one has
  \bequation\label{eq.direction_mean}
    \E_k[D_k] = \nabla_x \phi(X_k,\rho_k) + \rho_k \nabla c(X_k) \E_k[\Pcal(\Chat_k) - \Pcal(c(X_k))].
  \eequation
  In addition, for all $k \in \N{}$, one has
  \bequation\label{eq.direction_second_moment}
    \baligned
      \E[\|D_k\|^2]
        \leq&\ 2 \E[\|\nabla_x \phi(X_k,\rho_k)\|^2] + 6 \delta_{\nabla f}^2 + 6 \kappa_{\nabla \cbar}^2 \rho_k^2 \E[\|\Chat_k - c(X_k)\|^2] \\
        &\ + 6 \delta_{\nabla c}^2 \rho_k^2 \E[\|\Pcal(c(X_k))\|^2].
    \ealigned
  \eequation
\elemma
\bproof
  Consider arbitrary $k \in \N{}$.  By \eqref{eq.d}, one has
  \bequationNN
    D_k = \nabla \fbar(X_k,\xi_k^f) + \rho_k \nabla \cbar(X_k,\xi_k^J) \Pcal(\Chat_k).
  \eequationNN
  Hence, if $\E[\|\Chat_k - c(X_k)\|^2]$ is finite, so that the conditional expectations below are well defined, then by parts (a), (b), and (d) of Lemma~\ref{lem.estimates} one has that
  \begin{align*}
    \E_k[D_k]
    &= \E_k[\nabla \fbar(X_k,\xi_k^f)] + \rho_k \E_k[\nabla \cbar(X_k,\xi_k^J)] \E_k[\Pcal(\Chat_k)] \\
     &= \nabla f(X_k) + \rho_k \nabla c(X_k) \E_k[\Pcal(\Chat_k)],
  \end{align*}
  from which \eqref{eq.direction_mean} follows by \eqref{eq.merit_gradient} and the fact that $\Pcal(c(X_k))$ is $\Fcal_k$-measurable.  Now, toward proving \eqref{eq.direction_second_moment}, observe that by adding and subtracting a term and the fact that $\|u + v\|^2 \leq 2 \|u\|^2 + 2 \|v\|^2$ for any $(u,v) \in \R{n} \times \R{n}$, one has
  \bequation\label{eq.direction_second_moment_1}
    \|D_k\|^2 \leq 2 \|\nabla_x \phi(X_k,\rho_k)\|^2 + 2 \|D_k - \nabla_x \phi(X_k,\rho_k)\|^2.
  \eequation
  With respect to the latter term, by \eqref{eq.merit_gradient}, adding and subtracting a term, and the fact that $\|u + v + w\|^2 \leq 3 (\|u\|^2 + \|v\|^2 + \|w\|^2)$ for any $(u,v,w) \in \R{n} \times \R{n} \times \R{n}$, one has
  \begin{align*}
    2 \E_k[\|D_k - \nabla_x \phi(X_k,\rho_k)\|^2] =&\ 2 \E_k[\|(\nabla \fbar(X_k,\xi_k^f) - \nabla f(X_k)) \\
    &\ + \rho_k \nabla \cbar(X_k,\xi_k^J) (\Pcal(\Chat_k) - \Pcal(c(X_k))) \\
    &\ + \rho_k (\nabla \cbar(X_k,\xi_k^J) - \nabla c(X_k)) \Pcal(c(X_k))\|^2] \\
    \leq&\ 6 \E_k[\|\nabla \fbar(X_k,\xi_k^f) - \nabla f(X_k)\|^2] \\
    &\ + 6 \rho_k^2 \E_k[\|\nabla \cbar(X_k,\xi_k^J) (\Pcal(\Chat_k) - \Pcal(c(X_k)))\|^2] \\
    &\ + 6 \rho_k^2 \E_k[\|(\nabla \cbar(X_k,\xi_k^J) - \nabla c(X_k)) \Pcal(c(X_k))\|^2].
  \end{align*}
  On the right-hand side, the first term is at most $6 \delta_{\nabla f}^2$ by Lemma~\ref{lem.estimates}(a).  For the second term, by submultiplicativity of the spectral norm, the fact that $\Pcal(c(X_k))$ is $\Fcal_k$-measurable, parts (b) and (d) of Lemma~\ref{lem.estimates}, and Lemma~\ref{lem.functions}(a), one has
  \begin{align*}
    &\ 6 \rho_k^2 \E_k[\|\nabla \cbar(X_k,\xi_k^J) (\Pcal(\Chat_k) - \Pcal(c(X_k)))\|^2] \\
      \leq&\ 6 \rho_k^2 \E_k[\|\nabla \cbar(X_k,\xi_k^J)\|^2 \|\Pcal(\Chat_k) - \Pcal(c(X_k))\|^2] \\
      =&\ 6 \rho_k^2 \E_k[\|\nabla \cbar(X_k,\xi_k^J)\|^2] \E_k[\|\Pcal(\Chat_k) - \Pcal(c(X_k))\|^2] \\
      \leq&\ 6 \kappa_{\nabla \cbar}^2 \rho_k^2 \E_k[\|\Chat_k - c(X_k)\|^2].
  \end{align*}
  For the third term, since $\Pcal(c(X_k))$ is $\Fcal_k$-measurable, one has by Lemma~\ref{lem.estimates}(b) that
  \begin{align*}
    &\ 6 \rho_k^2 \E_k[\|(\nabla \cbar(X_k,\xi_k^J) - \nabla c(X_k)) \Pcal(c(X_k))\|^2] \\
      \leq&\ 6 \rho_k^2 \E_k[\|\nabla \cbar(X_k,\xi_k^J) - \nabla c(X_k)\|^2] \|\Pcal(c(X_k))\|^2 \leq 6 \delta_{\nabla c}^2 \rho_k^2 \|\Pcal(c(X_k))\|^2.
  \end{align*}
  Combining \eqref{eq.direction_second_moment_1} with these bounds and taking total expectation yields \eqref{eq.direction_second_moment}.
\eproof

%************
% Subsection
%************
\subsection{Bounds on Estimate Errors and Constraint Violations}\label{sec.bounds}

In this subsection, we prove bounds on the errors in the constraint function estimates and on the constraint violations that hold over all iterations.  We first prove a bound on each of these quantities in terms of its value in the prior iteration, then combine these bounds using an inductive argument.  Our results involve the constant
\bequationNN
  \tau := \min\left\{ \frac{\sigma_{\nabla c}^2}{6 L_{\|\Pcal \circ c\|^2} (2 L_{\cbar}^2 + 3 \delta_{\nabla c}^2)}, \frac{L_{\cbar}^4}{6 L_{\|\Pcal \circ c\|^2} \kappa_{\nabla \cbar}^2 \sigma_{\nabla c}^2}, \frac{\kappa_{\nabla f}^2 L_{\cbar}^2}{2 L_{\|\Pcal \circ c\|^2} \sigma_{\nabla c}^2 (2 \kappa_{\nabla f}^2 + 3 \delta_{\nabla f}^2)} \right\}
\eequationNN
along with the iteration index
\bequation\label{eq.k0}
  k_0 := \left\lceil \max\left\{ (2 \omega_1)^{3/2}, \left( \frac{72 L_{\cbar}^2 \kappa_{\nabla \cbar}^2 \eta_1^2 \rho_1^2}{\omega_1} \right)^3, \left( \frac{\eta_1 \rho_1}{\tau} \right)^2 \right\} \right\rceil.
\eequation
By \eqref{eq.sequences}, one has $\eta_k^2 \rho_k^2 / \omega_k = (\eta_1^2 \rho_1^2 / \omega_1) k^{-1/3}$ and $\eta_k \rho_k = \eta_1 \rho_1 k^{-1/2}$, so \eqref{eq.k0} implies
\bequation\label{eq.k0_conditions}
  \omega_k \leq \thalf,\ \ 72 L_{\cbar}^2 \kappa_{\nabla \cbar}^2 \eta_k^2 \rho_k^2 \leq \omega_k,\ \ \text{and}\ \ \eta_k \rho_k \leq \tau\ \ \text{for all}\ \ k \in \N{}\ \ \text{with}\ \ k \geq k_0.
\eequation
The index $k_0$ is employed in our analysis only. It does not need to be known by the algorithm.  If the initial values $(\eta_1,\rho_1,\omega_1)$ are such that the inequalities in \eqref{eq.k0_conditions} hold for $k = 1$, then $k_0 = 1$.  Otherwise, as shown in our analysis, the effect of the iterations prior to iteration $k_0$ is merely to influence the constants in our bounds.

Our first lemma in this subsection provides bounds on the mean-squared errors of the constraint function estimates and on the second moments of the search directions.

\blemma\label{lem.chat}
  One has $\E[\|\Chat_1 - c(X_1)\|^2] \leq \delta_c^2$. Also, for all $k \in \N{}$, the values $\E[\|\Chat_k - c(X_k)\|^2]$ and $\E[\|D_k\|^2]$ are finite (so \eqref{eq.direction_mean} holds by Lemma~\ref{lem.direction}) and satisfy
  \bequation\label{eq.direction_bound}
    \baligned
      \E[\|D_k\|^2]
        \leq&\ 4 \kappa_{\nabla f}^2 + 6 \delta_{\nabla f}^2 + (4 L_{\cbar}^2 + 6 \delta_{\nabla c}^2) \rho_k^2 \E[\|\Pcal(c(X_k))\|^2] \\
        &\ + 6 \kappa_{\nabla \cbar}^2 \rho_k^2 \E[\|\Chat_k - c(X_k)\|^2]
    \ealigned
  \eequation
  and
  \bequation\label{eq.chat_general}
    \baligned
      \E[\|\Chat_{k+1} - c(X_{k+1})\|^2]
        \leq&\ (1 - \omega_k)^2 \E[\|\Chat_k - c(X_k)\|^2] \\
        &\ + 6 L_{\cbar}^2 \eta_k^2 \E[\|D_k\|^2] + 3 \delta_c^2 \omega_k^2.
    \ealigned
  \eequation
  Finally, for all $k \in \N{}$ with $k \geq k_0$, one has
  \bequation\label{eq.chat_recursion}
    \baligned
      \E[\|\Chat_{k+1} - c(X_{k+1})\|^2]
        \leq&\ (1 - \omega_k) \E[\|\Chat_k - c(X_k)\|^2] + 3 \delta_c^2 \omega_k^2 \\
        &\ + 12 L_{\cbar}^2 (3 \delta_{\nabla f}^2 + 2 \kappa_{\nabla f}^2) \eta_k^2 \\
        &\ + 12 L_{\cbar}^2 (2 L_{\cbar}^2 + 3 \delta_{\nabla c}^2) \eta_k^2 \rho_k^2 \E[\|\Pcal(c(X_k))\|^2].
    \ealigned
  \eequation
\elemma
\bproof
  Since $X_1 = x_1 \in \Xcal$ and $\Chat_1 = \cbar(X_1,\xi_1^c)$, where $\xi_1^c$ has the distribution of $\xi^c$, it follows from Assumption~\ref{ass.estimates} that $\E[\|\Chat_1 - c(X_1)\|^2] \leq \delta_c^2$.  Next, observe that, for all $k \in \N{}$, the bound \eqref{eq.direction_bound} follows from \eqref{eq.direction_second_moment} and Lemma~\ref{lem.functions}(e).  Since $\E[\|\Pcal(c(X_k))\|^2] \leq \kappa_c^2$ by Lemma~\ref{lem.functions}(b), the bound \eqref{eq.direction_bound} shows that, for all $k \in \N{}$, the value $\E[\|D_k\|^2]$ is finite as long as $\E[\|\Chat_k - c(X_k)\|^2]$ is finite.

  Let us now prove by induction that, for all $k \in \N{}$, the value $\E[\|\Chat_k - c(X_k)\|^2]$ is finite and the inequality in \eqref{eq.chat_general} holds.  It has already been shown at the beginning of this proof that $\E[\|\Chat_1 - c(X_1)\|^2]$ is finite.  Now suppose that $\E[\|\Chat_k - c(X_k)\|^2]$ is finite for some $k \in \N{}$, meaning that $\E[\|D_k\|^2]$ is finite as well.  Defining
  \bequationNN
    V_{k+1} := (1 - \omega_k) (c(X_k) - \cbar(X_k,\xi_{k+1}^c)) + \cbar(X_{k+1},\xi_{k+1}^c) - c(X_{k+1}),
  \eequationNN
  it follows from Lemma~\ref{lem.estimates}(c) that $\E_{k+1}[V_{k+1}] = 0$ and it follows from \eqref{eq.chat} that
  \bequation\label{eq.chat_error}
    \Chat_{k+1} - c(X_{k+1}) = (1 - \omega_k) (\Chat_k - c(X_k)) + V_{k+1}.
  \eequation
  In addition, by rearranging terms, the fact that $\|u + v + w\|^2 \leq 3 (\|u\|^2 + \|v\|^2 + \|w\|^2)$ for any $(u,v,w) \in \R{m} \times \R{m} \times \R{m}$, Lemma~\ref{lem.functions}(b), Lemma~\ref{lem.estimates}(c), and the fact that $X_{k+1} - X_k = -\eta_k D_k$ is $\Fcal_{k+1}$-measurable, one has
  \begin{align*}
    \E_{k+1}[\|V_{k+1}\|^2]
    =&\ \E_{k+1}[\|(c(X_k) - c(X_{k+1})) - \omega_k (c(X_k) - \cbar(X_k,\xi_{k+1}^c)) \\
    &\ - (\cbar(X_k,\xi_{k+1}^c) - \cbar(X_{k+1},\xi_{k+1}^c))\|^2] \\
    \leq&\ 3 \|c(X_k) - c(X_{k+1})\|^2 + 3 \omega_k^2 \E_{k+1}[\|c(X_k) - \cbar(X_k,\xi_{k+1}^c)\|^2] \\
    &\ + 3 \E_{k+1}[\|\cbar(X_k,\xi_{k+1}^c) - \cbar(X_{k+1},\xi_{k+1}^c)\|^2] \\
    \leq&\ 6 L_{\cbar}^2 \|X_{k+1} - X_k\|^2 + 3 \delta_c^2 \omega_k^2 = 6 L_{\cbar}^2 \eta_k^2 \|D_k\|^2 + 3 \delta_c^2 \omega_k^2.
  \end{align*}
  Thus, $\E[\|V_{k+1}\|^2] \leq 6 L_{\cbar}^2 \eta_k^2 \E[\|D_k\|^2] + 3 \delta_c^2 \omega_k^2$, which is finite.  Hence, since $\Chat_k - c(X_k)$ is $\Fcal_{k+1}$-measurable and both it and $V_{k+1}$ have finite second moments, one finds that
  \bequationNN
    \E[(\Chat_k - c(X_k))^T V_{k+1}] = \E[(\Chat_k - c(X_k))^T \E_{k+1}[V_{k+1}]] = 0.
  \eequationNN
  Consequently, by \eqref{eq.chat_error}, one finds that
  \begin{align*}
    \E[\|\Chat_{k+1} - c(X_{k+1})\|^2]
     &= (1 - \omega_k)^2 \E[\|\Chat_k - c(X_k)\|^2] + \E[\|V_{k+1}\|^2] \\
     &\leq (1 - \omega_k)^2 \E[\|\Chat_k - c(X_k)\|^2] + 6 L_{\cbar}^2 \eta_k^2 \E[\|D_k\|^2] + 3 \delta_c^2 \omega_k^2,
  \end{align*}
  which shows that \eqref{eq.chat_general} holds and that $\E[\|\Chat_{k+1} - c(X_{k+1})\|^2]$ is finite.  This completes the induction and, as previously shown, it implies that $\E[\|D_k\|^2]$ is finite for all $k \in \N{}$.

  Finally, consider arbitrary $k \in \N{}$ with $k \geq k_0$.  By \eqref{eq.chat_general} and \eqref{eq.direction_bound}, one has
  \begin{align*}
    \E[\|\Chat_{k+1} - c(X_{k+1})\|^2]
    \leq&\ ((1 - \omega_k)^2 + 36 L_{\cbar}^2 \kappa_{\nabla \cbar}^2 \eta_k^2 \rho_k^2) \E[\|\Chat_k - c(X_k)\|^2] + 3 \delta_c^2 \omega_k^2 \\
    &\ + 12 L_{\cbar}^2 (3 \delta_{\nabla f}^2 + 2 \kappa_{\nabla f}^2) \eta_k^2 \\
    &\ + 12 L_{\cbar}^2 (2 L_{\cbar}^2 + 3 \delta_{\nabla c}^2) \eta_k^2 \rho_k^2 \E[\|\Pcal(c(X_k))\|^2],
  \end{align*}
  where, by \eqref{eq.k0_conditions}, one finds that
  \bequationNN
    (1 - \omega_k)^2 + 36 L_{\cbar}^2 \kappa_{\nabla \cbar}^2 \eta_k^2 \rho_k^2 = 1 - 2 \omega_k + \omega_k^2 + 36 L_{\cbar}^2 \kappa_{\nabla \cbar}^2 \eta_k^2 \rho_k^2 \leq 1 - 2 \omega_k + \thalf \omega_k + \thalf \omega_k = 1 - \omega_k.
  \eequationNN
  Combining these facts yields \eqref{eq.chat_recursion}, which completes the proof.
\eproof

Our next lemma provides a bound on the expected squared constraint violation in terms of that at the prior iterate and the error in the constraint function estimate.

\blemma\label{lem.violation}
  For all $k \in \N{}$ with $k \geq k_0$, one has
  \bequation\label{eq.violation_recursion}
    \baligned
      \E[\|\Pcal(c(X_{k+1}))\|^2]
        \leq&\ (1 - \thalf \sigma_{\nabla c}^2 \eta_k \rho_k) \E[\|\Pcal(c(X_k))\|^2] \\
        &\ + \frac{2 L_{\cbar}^4}{\sigma_{\nabla c}^2} \eta_k \rho_k \E[\|\Chat_k - c(X_k)\|^2] + \frac{2 \kappa_{\nabla f}^2 L_{\cbar}^2}{\sigma_{\nabla c}^2} \frac{\eta_k}{\rho_k}.
    \ealigned
  \eequation
\elemma
\bproof
  Consider arbitrary $k \in \N{}$ with $k \geq k_0$.  By Lemma~\ref{lem.functions}(c), the gradient of $\thalf \|\Pcal(c(\cdot))\|^2$, namely, $\nabla c(\cdot) \Pcal(c(\cdot))$, is Lipschitz continuous with constant $\thalf L_{\|\Pcal \circ c\|^2}$ over $\Xcal$, which under Assumption~\ref{ass.functions} is an open convex set that contains $X_k$ and $X_{k+1} = X_k - \eta_k D_k$.  Hence, by the fundamental theorem of calculus and the Lipschitz continuity of this gradient, one has the well-known upper bound
  \bequation\label{eq.violation_1}
    \baligned
      \thalf \|\Pcal(c(X_{k+1}))\|^2
        \leq&\ \thalf \|\Pcal(c(X_k))\|^2 - \eta_k (\nabla c(X_k) \Pcal(c(X_k)))^T D_k \\
        &\ + \tfrac14 L_{\|\Pcal \circ c\|^2} \eta_k^2 \|D_k\|^2.
    \ealigned
  \eequation
  Consider the second term on the right-hand side of \eqref{eq.violation_1}.  Since $\nabla c(X_k) \Pcal(c(X_k))$ is $\Fcal_k$-measurable and $\E[\|D_k\|^2]$ is finite by Lemma~\ref{lem.chat}, it follows from \eqref{eq.direction_mean}, \eqref{eq.merit_gradient}, the Cauchy--Schwarz inequality, submultiplicativity of the spectral norm, Jensen's inequality, Assumptions~\ref{ass.functions} and \ref{ass.eq.licq}, and parts (a) and (b) of Lemma~\ref{lem.functions} that
  \begin{align}
      &\ \E_k[(\nabla c(X_k) \Pcal(c(X_k)))^T D_k] \nonumber \\
      =&\ (\nabla c(X_k) \Pcal(c(X_k)))^T \nabla f(X_k) + \rho_k \|\nabla c(X_k) \Pcal(c(X_k))\|^2 \nonumber \\
      &\ + \rho_k (\nabla c(X_k) \Pcal(c(X_k)))^T \nabla c(X_k) \E_k[\Pcal(\Chat_k) - \Pcal(c(X_k))] \nonumber \\
      \geq&\ {-}\kappa_{\nabla f} L_{\cbar} \|\Pcal(c(X_k))\| + \sigma_{\nabla c}^2 \rho_k \|\Pcal(c(X_k))\|^2 \label{eq.violation_2} \\
      &\ - L_{\cbar}^2 \rho_k \|\Pcal(c(X_k))\| \E_k[\|\Chat_k - c(X_k)\|]. \nonumber
  \end{align}
  By the fact that $ab \leq \tfrac13 \sigma_{\nabla c}^2 \rho_k a^2 + \tfrac{3}{4 \sigma_{\nabla c}^2 \rho_k} b^2$ for any $(a,b) \in \R{} \times \R{}$, one has
  \bequationNN
    \kappa_{\nabla f} L_{\cbar} \|\Pcal(c(X_k))\| \leq \tfrac13 \sigma_{\nabla c}^2 \rho_k \|\Pcal(c(X_k))\|^2 + \frac{3 \kappa_{\nabla f}^2 L_{\cbar}^2}{4 \sigma_{\nabla c}^2 \rho_k},
  \eequationNN
  and, by the same fact along with Jensen's inequality, one has
  \bequationNN
    L_{\cbar}^2 \rho_k \|\Pcal(c(X_k))\| \E_k[\|\Chat_k - c(X_k)\|] \leq \tfrac13 \sigma_{\nabla c}^2 \rho_k \|\Pcal(c(X_k))\|^2 + \frac{3 L_{\cbar}^4 \rho_k}{4 \sigma_{\nabla c}^2} \E_k[\|\Chat_k - c(X_k)\|^2].
  \eequationNN
  Combining these bounds with \eqref{eq.violation_2}, then taking total expectation in \eqref{eq.violation_1}, yields
  \bequation\label{eq.violation_3}
    \baligned
      \thalf \E[\|\Pcal(c(X_{k+1}))\|^2]
        \leq&\ (\thalf - \tfrac13 \sigma_{\nabla c}^2 \eta_k \rho_k) \E[\|\Pcal(c(X_k))\|^2] \\
        &\ + \frac{3 L_{\cbar}^4}{4 \sigma_{\nabla c}^2} \eta_k \rho_k \E[\|\Chat_k - c(X_k)\|^2] + \frac{3 \kappa_{\nabla f}^2 L_{\cbar}^2}{4 \sigma_{\nabla c}^2} \frac{\eta_k}{\rho_k} \\
        &\ + \tfrac14 L_{\|\Pcal \circ c\|^2} \eta_k^2 \E[\|D_k\|^2].
    \ealigned
  \eequation
  With respect to the last term on the right-hand side of \eqref{eq.violation_3}, it follows from \eqref{eq.direction_bound}, the fact that $\eta_k \rho_k \leq \tau$ by \eqref{eq.k0_conditions}, and the definition of $\tau$ that
  \begin{align*}
    &\ \tfrac14 L_{\|\Pcal \circ c\|^2} \eta_k^2 \E[\|D_k\|^2] \\
      \leq&\ \thalf L_{\|\Pcal \circ c\|^2} (2 L_{\cbar}^2 + 3 \delta_{\nabla c}^2) (\eta_k \rho_k)^2 \E[\|\Pcal(c(X_k))\|^2] \\
      &\ + \tfrac32 L_{\|\Pcal \circ c\|^2} \kappa_{\nabla \cbar}^2 (\eta_k \rho_k)^2 \E[\|\Chat_k - c(X_k)\|^2] + \thalf L_{\|\Pcal \circ c\|^2} (2 \kappa_{\nabla f}^2 + 3 \delta_{\nabla f}^2) (\eta_k \rho_k) \frac{\eta_k}{\rho_k} \\
      \leq&\ \tfrac{1}{12} \sigma_{\nabla c}^2 \eta_k \rho_k \E[\|\Pcal(c(X_k))\|^2] + \frac{L_{\cbar}^4}{4 \sigma_{\nabla c}^2} \eta_k \rho_k \E[\|\Chat_k - c(X_k)\|^2] + \frac{\kappa_{\nabla f}^2 L_{\cbar}^2}{4 \sigma_{\nabla c}^2} \frac{\eta_k}{\rho_k}.
  \end{align*}
  Combining this bound with \eqref{eq.violation_3}, then multiplying by two, yields \eqref{eq.violation_recursion}.
\eproof

We now combine Lemmas~\ref{lem.chat} and \ref{lem.violation} to prove the main result of this subsection.  Since each of the bounds \eqref{eq.chat_recursion} and \eqref{eq.violation_recursion} involves both the error in a constraint function estimate and a constraint violation, the two sequences of these quantities need to be bounded simultaneously, which we accomplish by induction.  The result is stated in terms of the Lagrange multiplier estimates $\{Y_k\}$ defined in \S\ref{sec.assumptions}.

\btheorem\label{thm.bounds}
  There exists $(M_{\chat},M_y) \in \R{}_{>0} \times \R{}_{>0}$, dependent only on $(\eta_1,\rho_1,\omega_1)$ and the constants in Assumptions~\ref{ass.functions}, \ref{ass.eq.licq}, and \ref{ass.estimates}, such that, for all $k \in \N{}$,
  \bequation\label{eq.bounds}
    \E[\|\Chat_k - c(X_k)\|^2] \leq M_{\chat} k^{-2/3}\ \ \text{and}\ \ \E[\|Y_k\|^2] = \rho_k^2 \E[\|\Pcal(c(X_k))\|^2] \leq M_y.
  \eequation
  Consequently, for all $k \in \N{}$, one has $\E[\|\Pcal(c(X_k))\|^2] \leq (M_y / \rho_1^2) k^{-1/3}$.
\etheorem
\bproof
  Let us define the constant
  \bequation\label{eq.nu}
    \nu := 3 \delta_c^2 \omega_1^2 + 12 L_{\cbar}^2 (3 \delta_{\nabla f}^2 + 2 \kappa_{\nabla f}^2 + 2 L_{\cbar}^2 + 3 \delta_{\nabla c}^2) \eta_1^2
  \eequation
  and let $\kbar$ be the smallest element of $\N{}$ with $\kbar \geq k_0$ satisfying both
  \bequation\label{eq.kbar}
    (\kbar)^{1/3} \geq \max\left\{ \frac{4}{3 \omega_1}, \frac{32 \nu L_{\cbar}^4 \rho_1^2}{\omega_1 \sigma_{\nabla c}^4} \right\}\ \ \text{and}\ \ (\kbar)^{1/2} \geq \max\left\{ \frac{4}{3 \sigma_{\nabla c}^2 \eta_1 \rho_1}, \thalf \sigma_{\nabla c}^2 \eta_1 \rho_1 \right\}.
  \eequation
  By Lemma~\ref{lem.chat}, one has $\E[\|\Chat_1 - c(X_1)\|^2] \leq \delta_c^2$.  Thus, using \eqref{eq.direction_bound} and Lemma~\ref{lem.functions}(b) to bound the right-hand side of \eqref{eq.chat_general}, induction shows that, for all $k \in \N{}$, the value $\E[\|\Chat_k - c(X_k)\|^2]$ is bounded above by a constant that depends only on $k$, the initial values $(\eta_1,\rho_1,\omega_1)$, and the constants in Assumptions~\ref{ass.functions} and \ref{ass.estimates}.  Hence, since $\kbar$ depends only on the initial values and the constants in Assumptions~\ref{ass.functions}, \ref{ass.eq.licq}, and \ref{ass.estimates}, there exists $M_y \in \R{}_{>0}$ that depends only on these quantities such that
  \bequation\label{eq.My}
    M_y \geq \max\left\{ 1, \frac{16 \kappa_{\nabla f}^2 L_{\cbar}^2}{\sigma_{\nabla c}^4}, \rho_{\kbar}^2 \kappa_c^2, \frac{\omega_1}{2 \nu} \max_{k \in [\kbar]} k^{2/3} \E[\|\Chat_k - c(X_k)\|^2] \right\}.
  \eequation
  With such $M_y$, let us define $M_{\chat} := (2 \nu / \omega_1) M_y$.

  Let us now prove by induction that the inequalities in \eqref{eq.bounds} hold for all $k \in \N{}$.  First, consider arbitrary $k \in [\kbar]$.  By \eqref{eq.My} and the definition of $M_{\chat}$, one has
  \bequationNN
    \E[\|\Chat_k - c(X_k)\|^2] \leq \frac{2 \nu}{\omega_1} M_y k^{-2/3} = M_{\chat} k^{-2/3},
  \eequationNN
  and by Lemma~\ref{lem.functions}(b), the fact that $\{\rho_k\}$ is increasing, and \eqref{eq.My} one has
  \bequationNN
    \rho_k^2 \E[\|\Pcal(c(X_k))\|^2] \leq \rho_{\kbar}^2 \kappa_c^2 \leq M_y.
  \eequationNN
  Now suppose that the inequalities in \eqref{eq.bounds} hold for some $k \in \N{}$ with $k \geq \kbar$.  Our aim is to show that they hold with $k$ replaced by $k+1$.  For this purpose, one can employ the fact that, for any $a \in \R{}_{>0}$, convexity of the function $t \mapsto (1 + t)^{-a}$ over $\R{}_{\geq 0}$ implies that $(1 + t)^{-a} \geq 1 - a t$ for all $t \in \R{}_{\geq 0}$, from which it follows that
  \bequation\label{eq.bernoulli}
    (k+1)^{-a} = k^{-a} ( 1 + k^{-1} )^{-a} \geq k^{-a} - a k^{-a-1}.
  \eequation

  For the first inequality in \eqref{eq.bounds}, it follows from \eqref{eq.chat_recursion} (since $k \geq \kbar \geq k_0$), \eqref{eq.sequences}, the supposition that the second inequality in \eqref{eq.bounds} holds, $M_y \geq 1$, and \eqref{eq.nu} that
  \begin{align*}
    \E[\|\Chat_{k+1} - c(X_{k+1})\|^2]
        \leq&\ (1 - \omega_k) \E[\|\Chat_k - c(X_k)\|^2] + 3 \delta_c^2 \omega_1^2 k^{-4/3} \\
        &\ + 12 L_{\cbar}^2 (3 \delta_{\nabla f}^2 + 2 \kappa_{\nabla f}^2) \eta_1^2 k^{-4/3} \\
        &\ + 12 L_{\cbar}^2 (2 L_{\cbar}^2 + 3 \delta_{\nabla c}^2) \eta_1^2 k^{-4/3} M_y \\
        \leq&\ (1 - \omega_k) \E[\|\Chat_k - c(X_k)\|^2] + \nu M_y k^{-4/3}.
  \end{align*}
  Hence, by the supposition that the first inequality in \eqref{eq.bounds} holds, $1 - \omega_k \geq 0$, $\nu M_y = \thalf \omega_1 M_{\chat}$, $k^{1/3} \geq (\kbar)^{1/3} \geq 4/(3\omega_1)$ by \eqref{eq.kbar}, and \eqref{eq.bernoulli} with $a = 2/3$, one finds that
  \begin{align*}
      \E[\|\Chat_{k+1} - c(X_{k+1})\|^2]
        &\leq (1 - \omega_1 k^{-2/3}) M_{\chat} k^{-2/3} + \thalf \omega_1 M_{\chat} k^{-4/3} \\
        &= M_{\chat} k^{-2/3} - \thalf \omega_1 M_{\chat} k^{-4/3} \\
        &\leq M_{\chat} k^{-2/3} - \tfrac23 M_{\chat} k^{-5/3} \leq M_{\chat} (k+1)^{-2/3},
  \end{align*}
  as desired.  With respect to the second inequality in \eqref{eq.bounds}, observe that \eqref{eq.kbar} implies that $1 - \thalf \sigma_{\nabla c}^2 \eta_k \rho_k = 1 - \thalf \sigma_{\nabla c}^2 \eta_1 \rho_1 k^{-1/2} \geq 0$.  Hence, it follows from \eqref{eq.violation_recursion} (which holds since $k \geq \kbar \geq k_0$), \eqref{eq.sequences}, and the supposition that \eqref{eq.bounds} holds that
  \bequation\label{eq.bounds_1}
    \baligned
      \E[\|\Pcal(c(X_{k+1}))\|^2]
        \leq&\ (1 - \thalf \sigma_{\nabla c}^2 \eta_1 \rho_1 k^{-1/2}) \frac{M_y}{\rho_1^2} k^{-1/3} \\
        &\ + \frac{2 L_{\cbar}^4 \eta_1 \rho_1 M_{\chat}}{\sigma_{\nabla c}^2} k^{-7/6} + \frac{2 \kappa_{\nabla f}^2 L_{\cbar}^2 \eta_1}{\sigma_{\nabla c}^2 \rho_1} k^{-5/6}.
    \ealigned
  \eequation
  With respect to the last two terms on the right-hand side of \eqref{eq.bounds_1}, by the definition of $M_{\chat}$ and the fact that $k^{1/3} \geq (\kbar)^{1/3} \geq 32 \nu L_{\cbar}^4 \rho_1^2 / (\omega_1 \sigma_{\nabla c}^4)$ by \eqref{eq.kbar}, and by the fact that $M_y \geq 16 \kappa_{\nabla f}^2 L_{\cbar}^2 / \sigma_{\nabla c}^4$ by \eqref{eq.My}, one finds, respectively, that
  \begin{align*}
      \frac{2 L_{\cbar}^4 \eta_1 \rho_1 M_{\chat}}{\sigma_{\nabla c}^2} k^{-7/6} = \frac{4 \nu L_{\cbar}^4 \eta_1 \rho_1 M_y}{\omega_1 \sigma_{\nabla c}^2} k^{-1/3} k^{-5/6} &\leq \frac{\sigma_{\nabla c}^2 \eta_1 M_y}{8 \rho_1} k^{-5/6} \\
      \text{and}\ \ \frac{2 \kappa_{\nabla f}^2 L_{\cbar}^2 \eta_1}{\sigma_{\nabla c}^2 \rho_1} k^{-5/6} &\leq \frac{\sigma_{\nabla c}^2 \eta_1 M_y}{8 \rho_1} k^{-5/6}.
  \end{align*}
  Combining these bounds with \eqref{eq.bounds_1}, then using \eqref{eq.kbar}, which ensures that $k^{1/2} \geq (\kbar)^{1/2} \geq 4 / (3 \sigma_{\nabla c}^2 \eta_1 \rho_1)$, along with \eqref{eq.bernoulli} with $a = 1/3$, one finds that
  \begin{align*}
      \E[\|\Pcal(c(X_{k+1}))\|^2]
        &\leq \frac{M_y}{\rho_1^2} k^{-1/3} - \frac{\sigma_{\nabla c}^2 \eta_1 M_y}{2 \rho_1} k^{-5/6} + \frac{\sigma_{\nabla c}^2 \eta_1 M_y}{4 \rho_1} k^{-5/6} \\
        &= \frac{M_y}{\rho_1^2} k^{-1/3} - \frac{\sigma_{\nabla c}^2 \eta_1 M_y}{4 \rho_1} k^{-5/6} \\
        &\leq \frac{M_y}{\rho_1^2} k^{-1/3} - \frac{M_y}{3 \rho_1^2} k^{-4/3} \leq \frac{M_y}{\rho_1^2} (k+1)^{-1/3} = \frac{M_y}{\rho_{k+1}^2},
  \end{align*}
  as desired.  This completes the induction, so the inequalities in \eqref{eq.bounds} hold for all $k \in \N{}$.  The final desired conclusion follows from \eqref{eq.bounds} and \eqref{eq.sequences}.
\eproof

Theorem~\ref{thm.bounds} shows that the mean-squared errors of the constraint function estimates vanish at least as fast as the averaging weights, and that the expected squared constraint violations vanish at a sublinear rate over the entire sequence of iterates.  It also shows that the Lagrange multiplier estimates are bounded in mean square---and hence, by Jensen's inequality, in expectation---despite the fact that they are defined with respect to a penalty parameter sequence that diverges.  As should be expected, the constants $M_{\chat}$ and $M_y$ depend on how the initial values $(\eta_1,\rho_1,\omega_1)$ compare with the constants in Assumptions~\ref{ass.functions}, \ref{ass.eq.licq}, and \ref{ass.estimates}. In particular, they depend on the indices $k_0$ and $\kbar$, which are large if the initial values are chosen poorly.

%************
% Subsection
%************
\subsection{Worst-Case Sample Complexity}\label{sec.complexity}

In this subsection, we prove our worst-case sample complexity result for Algorithm~\ref{alg.pmse}.  We first bound the expected value of the merit function in terms of its value in the prior iteration, then combine this bound with Theorem~\ref{thm.bounds} to bound the expected KKT residual at the returned point.

Our first lemma in this subsection shows that, in each iteration, the expected value of the merit function decreases in proportion to the expected squared norm of its gradient, up to terms that are due to the error in the constraint function estimate, the second moment of the search direction, and the increase in the penalty parameter.

\blemma\label{lem.merit}
  For all $k \in \N{}$, the value $\E[\phi(X_k,\rho_k)]$ is finite and
  \bequation\label{eq.merit_recursion}
    \baligned
      \E[\phi(X_{k+1},\rho_{k+1})]
        \leq&\ \E[\phi(X_k,\rho_k)] - \tfrac34 \eta_k \E[\|\nabla_x \phi(X_k,\rho_k)\|^2] \\
        &\ + L_{\cbar}^2 \eta_k \rho_k^2 \E[\|\Chat_k - c(X_k)\|^2] \\
        &\ + \thalf (L_{\nabla f} + \thalf \rho_k L_{\|\Pcal \circ c\|^2}) \eta_k^2 \E[\|D_k\|^2] \\
        &\ + \thalf (\rho_{k+1} - \rho_k) \E[\|\Pcal(c(X_{k+1}))\|^2].
    \ealigned
  \eequation
\elemma
\bproof
  Since $X_1 = x_1$, the value $\E[\phi(X_1,\rho_1)] = \phi(x_1,\rho_1)$ is finite.  Now consider arbitrary $k \in \N{}$ and suppose that $\E[\phi(X_k,\rho_k)]$ is finite.  By Lemma~\ref{lem.functions}(d), the function $\nabla_x \phi(\cdot,\rho_k)$ is Lipschitz continuous with constant $L_{\nabla f} + \thalf \rho_k L_{\|\Pcal \circ c\|^2}$ over $\Xcal$, which under Assumption~\ref{ass.functions} is an open convex set that contains $X_k$ and $X_{k+1} = X_k - \eta_k D_k$.  Hence, as in the proof of Lemma~\ref{lem.violation}, one has
  \bequation\label{eq.merit_1}
    \baligned
      \phi(X_{k+1},\rho_k)
        \leq&\ \phi(X_k,\rho_k) - \eta_k \nabla_x \phi(X_k,\rho_k)^T D_k \\
        &\ + \thalf (L_{\nabla f} + \thalf \rho_k L_{\|\Pcal \circ c\|^2}) \eta_k^2 \|D_k\|^2.
    \ealigned
  \eequation
  Consider the second term on the right-hand side of \eqref{eq.merit_1}.  Since $\nabla_x \phi(X_k,\rho_k)$ is $\Fcal_k$-measurable and, by parts (b) and (e) of Lemma~\ref{lem.functions}, bounded in norm, and since $\E[\|D_k\|^2]$ is finite by Lemma~\ref{lem.chat}, it follows from \eqref{eq.direction_mean}, the Cauchy--Schwarz inequality, submultiplicativity of the spectral norm, Jensen's inequality, parts (a) and (b) of Lemma~\ref{lem.functions}, and the fact that $ab \leq \tfrac14 a^2 + b^2$ for any $(a,b) \in \R{} \times \R{}$ that
  \begin{align*}
      &\ \E_k[\nabla_x \phi(X_k,\rho_k)^T D_k] \\
      =&\ \|\nabla_x \phi(X_k,\rho_k)\|^2 + \rho_k \nabla_x \phi(X_k,\rho_k)^T \nabla c(X_k) \E_k[\Pcal(\Chat_k) - \Pcal(c(X_k))] \\
      \geq&\ \|\nabla_x \phi(X_k,\rho_k)\|^2 - L_{\cbar} \rho_k \|\nabla_x \phi(X_k,\rho_k)\| \E_k[\|\Chat_k - c(X_k)\|] \\
      \geq&\ \tfrac34 \|\nabla_x \phi(X_k,\rho_k)\|^2 - L_{\cbar}^2 \rho_k^2 \E_k[\|\Chat_k - c(X_k)\|^2].
  \end{align*}
  Combining this bound with \eqref{eq.merit_1}, then taking total expectation, yields
  \begin{align*}
      \E[\phi(X_{k+1},\rho_k)]
        \leq&\ \E[\phi(X_k,\rho_k)] - \tfrac34 \eta_k \E[\|\nabla_x \phi(X_k,\rho_k)\|^2] \\
        &\ + L_{\cbar}^2 \eta_k \rho_k^2 \E[\|\Chat_k - c(X_k)\|^2] \\
        &\ + \thalf (L_{\nabla f} + \thalf \rho_k L_{\|\Pcal \circ c\|^2}) \eta_k^2 \E[\|D_k\|^2],
  \end{align*}
  from which \eqref{eq.merit_recursion} follows since, by \eqref{eq.merit}, one has
  \bequationNN
    \phi(X_{k+1},\rho_{k+1}) = \phi(X_{k+1},\rho_k) + \thalf (\rho_{k+1} - \rho_k) \|\Pcal(c(X_{k+1}))\|^2.
  \eequationNN
  Finally, since each term on the right-hand side of \eqref{eq.merit_recursion} is finite---by the supposition that $\E[\phi(X_k,\rho_k)]$ is finite, parts (b) and (e) of Lemma~\ref{lem.functions}, and Lemma~\ref{lem.chat}---and since $\phi(X_{k+1},\rho_{k+1}) \geq f_{\inf}$ under Assumption~\ref{ass.functions}, it follows that $\E[\phi(X_{k+1},\rho_{k+1})]$ is finite.  Hence, the desired conclusions hold for all $k \in \N{}$ by induction.
\eproof

We now prove our main result.  Recall from \S\ref{sec.assumptions} that, for a given $K \in \N{}$, the point that is returned by the algorithm is $X_{\Khat}$, where $\Khat$ is uniformly distributed over $[K]$ and is independent of the samples that have been generated to compute the iterates.  Recall also that $Y_k = \rho_k \Pcal(c(X_k))$ for all $k \in \N{}$, so that, by \eqref{eq.merit_gradient}, one has
\bequation\label{eq.merit_gradient_y}
  \nabla_x \phi(X_k,\rho_k) = \nabla f(X_k) + \nabla c(X_k) Y_k\ \ \text{for all}\ \ k \in \N{}.
\eequation
In what follows, an expectation of a quantity that involves $\Khat$ is taken with respect to the joint distribution of all of the random variables in the stochastic process and $\Khat$.

\btheorem\label{thm.complexity}
  There exists $M_\phi \in \R{}_{>0}$, dependent only on $\phi(x_1,\rho_1) - f_{\inf}$, the initial values $(\eta_1,\rho_1,\omega_1)$, and the constants in Assumptions~\ref{ass.functions}, \ref{ass.eq.licq}, and \ref{ass.estimates}, such that, with $M_y$ from Theorem~\ref{thm.bounds}, for all $K \in \N{}$, one has
  \begin{align}
    \E[\|\nabla f(X_{\Khat}) + \nabla c(X_{\Khat}) Y_{\Khat}\|^2] &\leq M_\phi (1 + \ln K) K^{-1/3}, \label{eq.kkt_stationarity} \\
    \E[\|\Pcal(c(X_{\Khat}))\|^2] &\leq \frac{3 M_y}{2 \rho_1^2} K^{-1/3}, \label{eq.kkt_feasibility} \\
    \text{and}\ \ \E\left[ \sum_{j \in \Ical} |[Y_{\Khat}]_j c_j(X_{\Khat})| \right] &\leq \frac{6 M_y}{5 \rho_1} K^{-1/6}. \label{eq.kkt_complementarity}
  \end{align}
  Consequently, with $M := M_\phi^{1/2} + (3 M_y / 2)^{1/2} / \rho_1 + 6 M_y / (5 \rho_1)$, for all $K \in \N{}$,
  \bequation\label{eq.kkt_residual}
    \baligned
      &\ \E\left[ \|\nabla f(X_{\Khat}) + \nabla c(X_{\Khat}) Y_{\Khat}\| + \|\Pcal(c(X_{\Khat}))\| + \sum_{j \in \Ical} |[Y_{\Khat}]_j c_j(X_{\Khat})| \right] \\
      \leq&\ M (1 + \ln K)^{1/2} K^{-1/6}.
    \ealigned
  \eequation
\etheorem
\bproof
  Consider arbitrary $K \in \N{}$.  Since $\Khat$ is uniformly distributed over $[K]$ and is independent of the samples used to generate the iterates, it follows for any function $g : \R{n} \times \R{m} \to \R{}_{\geq 0}$ for which the expectations are well defined that
  \bequation\label{eq.khat}
    \E[g(X_{\Khat},Y_{\Khat})] = \frac{1}{K} \sum_{k=1}^K \E[g(X_k,Y_k)].
  \eequation
  Also observe that, for any $p \in (0,1)$ and $q \in \R{}_{>1}$, one has
  \bequation\label{eq.sums}
    \sum_{k=1}^K k^{-p} \leq \int_0^K t^{-p} dt = \frac{K^{1-p}}{1-p},\ \ \sum_{k=1}^K k^{-1} \leq 1 + \ln K,\ \ \text{and}\ \ \sum_{k=1}^K k^{-q} \leq \frac{q}{q-1},
  \eequation
  where the latter two follow from the fact that $\sum_{k=2}^K k^{-q} \leq \int_1^K t^{-q} dt$ for any $q \in \R{}_{>0}$.

  First, by \eqref{eq.khat}, Theorem~\ref{thm.bounds}, \eqref{eq.sequences}, and \eqref{eq.sums} with $p = 1/3$, one has
  \bequationNN
    \E[\|\Pcal(c(X_{\Khat}))\|^2] = \frac{1}{K} \sum_{k=1}^K \E[\|\Pcal(c(X_k))\|^2] \leq \frac{M_y}{\rho_1^2 K} \sum_{k=1}^K k^{-1/3} \leq \frac{3 M_y}{2 \rho_1^2} K^{-1/3},
  \eequationNN
  which is \eqref{eq.kkt_feasibility}.  Second, for all $k \in \N{}$ and $j \in \Ical$, it follows from \eqref{eq.P} and the definition of~$Y_k$ that $[Y_k]_j = \rho_k \max\{0,c_j(X_k)\} = \rho_k [\Pcal(c(X_k))]_j$, from which it follows that
  \bequationNN
    \sum_{j \in \Ical} |[Y_k]_j c_j(X_k)| = \rho_k \sum_{j \in \Ical} [\Pcal(c(X_k))]_j^2 \leq \rho_k \|\Pcal(c(X_k))\|^2.
  \eequationNN
  Hence, by \eqref{eq.khat}, Theorem~\ref{thm.bounds}, \eqref{eq.sequences}, and \eqref{eq.sums} with $p = 1/6$, one has
  \begin{align*}
      \E\left[ \sum_{j \in \Ical} |[Y_{\Khat}]_j c_j(X_{\Khat})| \right]
        &\leq \frac{1}{K} \sum_{k=1}^K \rho_k \E[\|\Pcal(c(X_k))\|^2] \\
        &\leq \frac{1}{K} \sum_{k=1}^K \frac{M_y}{\rho_k} = \frac{M_y}{\rho_1 K} \sum_{k=1}^K k^{-1/6} \leq \frac{6 M_y}{5 \rho_1} K^{-1/6},
  \end{align*}
  which is \eqref{eq.kkt_complementarity}.

  Let us now prove \eqref{eq.kkt_stationarity}.  By \eqref{eq.direction_bound}, Theorem~\ref{thm.bounds}, and the fact that \eqref{eq.sequences} implies $\rho_k^2 k^{-2/3} = \rho_1^2 k^{-1/3} \leq \rho_1^2$ for all $k \in \N{}$, one finds that
  \bequationNN
    \E[\|D_k\|^2] \leq M_D := 4 \kappa_{\nabla f}^2 + 6 \delta_{\nabla f}^2 + (4 L_{\cbar}^2 + 6 \delta_{\nabla c}^2) M_y + 6 \kappa_{\nabla \cbar}^2 \rho_1^2 M_{\chat}\ \ \text{for all}\ \ k \in \N{}.
  \eequationNN
  In addition, by Theorem~\ref{thm.bounds} and the fact that $\{\rho_k\}$ is increasing, one finds that
  \bequationNN
    \thalf (\rho_{k+1} - \rho_k) \E[\|\Pcal(c(X_{k+1}))\|^2] \leq \frac{M_y (\rho_{k+1} - \rho_k)}{2 \rho_{k+1}^2} \leq \frac{M_y}{2} \left( \frac{1}{\rho_k} - \frac{1}{\rho_{k+1}} \right)\ \ \text{for all}\ \ k \in \N{}.
  \eequationNN
  Hence, by Lemma~\ref{lem.merit}, Theorem~\ref{thm.bounds}, and \eqref{eq.sequences}, one has for all $k \in \N{}$ that
  \begin{align*}
      \tfrac34 \eta_k \E[\|\nabla_x \phi(X_k,\rho_k)\|^2]
        \leq&\ \E[\phi(X_k,\rho_k)] - \E[\phi(X_{k+1},\rho_{k+1})] + L_{\cbar}^2 \eta_1 \rho_1^2 M_{\chat} k^{-1} \\
        &\ + \thalf L_{\nabla f} \eta_1^2 M_D k^{-4/3} + \tfrac14 L_{\|\Pcal \circ c\|^2} \eta_1^2 \rho_1 M_D k^{-7/6} \\
        &\ + \frac{M_y}{2} \left( \frac{1}{\rho_k} - \frac{1}{\rho_{k+1}} \right).
  \end{align*}
  Summing over $k \in [K]$, then using $\phi(X_1,\rho_1) = \phi(x_1,\rho_1)$, $\phi(X_{K+1},\rho_{K+1}) \geq f_{\inf}$, $\sum_{k=1}^K (1/\rho_k - 1/\rho_{k+1}) \leq 1/\rho_1$, and \eqref{eq.sums} with $q \in \{4/3,7/6\}$, one finds that
  \bequation\label{eq.complexity_1}
    \baligned
      \tfrac34 \sum_{k=1}^K \eta_k \E[\|\nabla_x \phi(X_k,\rho_k)\|^2]
        \leq&\ \phi(x_1,\rho_1) - f_{\inf} + L_{\cbar}^2 \eta_1 \rho_1^2 M_{\chat} (1 + \ln K) \\
        &\ + 2 L_{\nabla f} \eta_1^2 M_D + \tfrac74 L_{\|\Pcal \circ c\|^2} \eta_1^2 \rho_1 M_D + \frac{M_y}{2 \rho_1}.
    \ealigned
  \eequation
  On the other hand, by the fact that $\{\eta_k\}$ is decreasing, \eqref{eq.merit_gradient_y}, \eqref{eq.khat}, and \eqref{eq.sequences},
  \begin{align*}
      \sum_{k=1}^K \eta_k \E[\|\nabla_x \phi(X_k,\rho_k)\|^2]
        &\geq \eta_K \sum_{k=1}^K \E[\|\nabla f(X_k) + \nabla c(X_k) Y_k\|^2] \\
        &= \eta_1 K^{1/3} \E[\|\nabla f(X_{\Khat}) + \nabla c(X_{\Khat}) Y_{\Khat}\|^2].
  \end{align*}
  Combining this bound with \eqref{eq.complexity_1}, one finds that \eqref{eq.kkt_stationarity} holds with
  \begin{align*}
      M_\phi := \frac{4}{3 \eta_1} \bigg( &\phi(x_1,\rho_1) - f_{\inf} + L_{\cbar}^2 \eta_1 \rho_1^2 M_{\chat} \\
      &+ 2 L_{\nabla f} \eta_1^2 M_D + \tfrac74 L_{\|\Pcal \circ c\|^2} \eta_1^2 \rho_1 M_D + \frac{M_y}{2 \rho_1} \bigg),
  \end{align*}
  which, by Theorem~\ref{thm.bounds}, depends only on the quantities that are stated in the theorem.

  Finally, \eqref{eq.kkt_residual} follows from \eqref{eq.kkt_stationarity}--\eqref{eq.kkt_complementarity} along with Jensen's inequality, which implies that the expected value of each of the first two terms on the left of \eqref{eq.kkt_residual} is at most the square root of the expected value of its square, and $1 \leq (1 + \ln K)^{1/2}$.
\eproof

Our worst-case sample complexity result is the following corollary.

\bcorollary\label{cor.complexity}
  With $M$ defined as in Theorem~\ref{thm.complexity}, for any $\epsilon \in \R{}_{>0}$, let
  \bequationNN
    t_\epsilon := \max\left\{ 1, \frac{M}{\epsilon} \right\}\ \ \text{and}\ \ K_\epsilon := \left\lceil 729 t_\epsilon^6 (1 + 2 \ln t_\epsilon)^3 \right\rceil.
  \eequationNN
  Then, for any $\epsilon \in \R{}_{>0}$ and $K \in \N{}$ with $K \geq K_\epsilon$, the point $X_{\Khat}$ that is returned by Algorithm~\ref{alg.pmse} is $\epsilon$-stationary in expectation for problem~\eqref{prob.main} (recall Definition~\ref{def.stationary}).  Consequently, since the algorithm draws $3K - 2$ samples when the iteration limit is $K$, the number of samples that it requires in order to return a point that is $\epsilon$-stationary in expectation is at most $3 K_\epsilon - 2$, which is $\Ocal(\epsilon^{-6} (\ln(\epsilon^{-1}))^3) = \tilde\Ocal(\epsilon^{-6})$.
\ecorollary
\bproof
  Consider arbitrary $\epsilon \in \R{}_{>0}$ and $K \in \N{}$ with $K \geq K_\epsilon$, and let $t := t_\epsilon$.  The function $u \mapsto u - t^2 (1 + 3 \ln u)$ is nondecreasing over $[3 t^2,\infty)$.  With $\ubar := 9 t^2 (1 + 2 \ln t)$, which is at least $3 t^2$ since $t \geq 1$, one has by $\ln(1 + 2 \ln t) \leq 2 \ln t$ and $3 \ln 9 < 8$ that
  \begin{align*}
      \ubar - t^2 (1 + 3 \ln \ubar)
        &= 8 t^2 + 12 t^2 \ln t - 3 t^2 \ln 9 - 3 t^2 \ln(1 + 2 \ln t) \\
        &\geq (8 - 3 \ln 9) t^2 + 6 t^2 \ln t > 0.
  \end{align*}
  Hence, since $K^{1/3} \geq K_\epsilon^{1/3} \geq \ubar$ and the function above is nondecreasing, one finds that $K^{1/3} \geq t^2 (1 + 3 \ln K^{1/3}) = t^2 (1 + \ln K)$, which along with the definition of $t$ shows that $M (1 + \ln K)^{1/2} K^{-1/6} \leq M / t \leq \epsilon$.  Thus, by Theorem~\ref{thm.complexity}, the inequality \eqref{eq.stationary} holds with $(X,Y) = (X_{\Khat},Y_{\Khat})$, where $[Y_{\Khat}]_j \geq 0$ for all $j \in \Ical$ by \eqref{eq.P}, so $X_{\Khat}$ is $\epsilon$-stationary in expectation.  The remainder follows since Algorithm~\ref{alg.pmse} draws one sample prior to its loop and three in each of its $K - 1$ iterations.
\eproof

Let us close this section with a few remarks.  First, the bounds in Theorem~\ref{thm.complexity} hold for all $K \in \N{}$ with constants that do not depend on $K$, which is to say that the iteration limit does not need to be chosen in advance in order for our guarantees to hold.  Second, whereas the bounds in Theorem~\ref{thm.complexity} pertain to an iterate that is selected at random, the bound on the expected squared constraint violation in Theorem~\ref{thm.bounds} holds at every iterate.  Third, the logarithmic factor in \eqref{eq.kkt_stationarity} is due to the errors in the constraint function estimates, which contribute a term to our bound on the expected decrease of the merit function that is proportional to $k^{-1}$ in iteration $k \in \N{}$.

Finally, let us provide an informal justification for the exponents in \eqref{eq.sequences}.  Suppose that the algorithm were to employ $\eta_k = \eta_1 k^{-a}$, $\rho_k = \rho_1 k^{b}$, and $\omega_k = \omega_1 k^{-c}$ for all $k \in \N{}$ for some $(a,b,c) \in \R{}_{>0} \times \R{}_{>0} \times \R{}_{>0}$.  Since a bound of the form $u_{k+1} \leq (1 - \alpha_k) u_k + \beta_k$ suggests that $u_k$ is at best proportional to $\beta_k / \alpha_k$, the best bounds that can be expected are that the expected squared constraint violation at iterate $k$ is proportional to $\rho_k^{-2}$, i.e., to $k^{-2b}$, and that the mean-squared error of the constraint function estimate in iteration $k$ is proportional to $(\omega_k^2 + \eta_k^2) / \omega_k$, i.e., to $k^{\max\{-c,c-2a\}}$; see \eqref{eq.violation_recursion} and \eqref{eq.chat_recursion}, respectively.  Then, following the proof of Theorem~\ref{thm.complexity}, the terms that involve $\phi(x_1,\rho_1) - f_{\inf}$, the errors in the constraint function estimates, and the second moments of the search directions lead to a bound on the left-hand side of \eqref{eq.kkt_stationarity} that, ignoring logarithmic factors, is proportional to $K$ to the power of the largest element of $\{a-1,2b-c,2b+c-2a,b-a\}$.  Overall, the square of the expected KKT residual is bounded, ignoring logarithmic factors, in proportion to $K^v$, where
\bequationNN
  v := \max\{a - 1, -2b, 2b - c, 2b + c - 2a, b - a\}.
\eequationNN
Since $2(a - 1) + 2(-2b) + (2b - c) + (2b + c - 2a) = -2$, it follows that $6v \geq -2$, i.e., that $v \geq -1/3$, and that this lower bound is attained if and only if each of the first four elements in the definition of $v$ is equal to $-1/3$, i.e., if and only if $(a,b,c) = (2/3,1/6,2/3)$, in which case $b - a = -1/2$.  These are the exponents in \eqref{eq.sequences}, with which one obtains, as in Theorem~\ref{thm.complexity}, that the expected KKT residual is bounded in proportion to $K^{-1/6}$, ignoring logarithmic factors.

%*********
% Section
%*********
\section{Conclusion}\label{sec.conclusion}

We have proposed and analyzed a stochastic quadratic penalty algorithm for solving smooth nonconvex optimization problems in which the objective function and the functions defining both equality and inequality constraints are defined by expectations.  The algorithm has a single-loop structure, requires only three samples in each iteration, does not require the solution of a linear system or any other subproblem, and employs prescribed step-size, penalty-parameter, and averaging-weight sequences that depend on neither a target accuracy nor a limit on the number of iterations, a combination that is not offered by any other method in Table~\ref{tab.comparison} that handles inequality constraints directly.  A key feature of the algorithm is that a recursive variance-reduction technique is employed for the constraint function estimates only, since it is the errors in these estimates that are magnified by a penalty parameter that diverges.  Thus, mean-square Lipschitz continuity is required only of the stochastic constraint functions.  Under this assumption and a common constraint regularity condition for stochastic penalty methods, we have proved that, from any initial point and without knowledge of any problem-dependent constant, the algorithm returns a point that is $\epsilon$-stationary in expectation with a worst-case sample complexity of $\tilde\Ocal(\epsilon^{-6})$.  We have also proved that the expected squared constraint violation vanishes at a sublinear rate over the entire sequence of iterates, and that the Lagrange multiplier estimates that correspond to the iterates remain bounded in mean square even though the penalty parameter sequence diverges.

\bibliographystyle{plain}
\bibliography{references}

@inproceedings{alacaoglu2024complexity,
  title={Complexity of single loop algorithms for nonlinear programming with stochastic objective and constraints},
  author={Alacaoglu, Ahmet and Wright, Stephen J.},
  booktitle={Proceedings of the 27th International Conference on Artificial Intelligence and Statistics},
  series={Proceedings of Machine Learning Research},
  volume={238},
  pages={4627--4635},
  year={2024},
  publisher={PMLR}
}

@article{liu2026spider,
  title={A {SPIDER}-Type Stochastic Subgradient Method for Expectation-Constrained Nonconvex Nonsmooth Optimization},
  author={Liu, Wei and Xu, Yangyang},
  journal={SIAM Journal on Optimization},
  volume={36},
  number={2},
  pages={1125--1153},
  year={2026},
  publisher={SIAM},
  doi={10.1137/25M1730703}
}

@article{li2024retention,
  title={A Retention-Centric Framework for Continual Learning with Guaranteed Model Developmental Safety},
  author={Li, Gang and Yu, Wendi and Yao, Yao and Tong, Wei and Liang, Yingbin and Lin, Qihang and Yang, Tianbao},
  journal={arXiv preprint arXiv:2410.03955},
  year={2024}
}

@misc{cui2025exact,
  title={An exact penalty method for stochastic equality-constrained optimization},
  author={Cui, Yawen and Shi, Qiankun and Wang, Xiao and Xiao, Xiantao},
  howpublished={Optimization Online},
  year={2025},
  url={https://optimization-online.org/?p=32429}
}

@inproceedings{cutkosky2019storm,
  title={Momentum-based variance reduction in non-convex {SGD}},
  author={Cutkosky, Ashok and Orabona, Francesco},
  booktitle={Advances in Neural Information Processing Systems},
  volume={32},
  year={2019}
}

@book{nocedal2006numerical,
  title={Numerical Optimization},
  author={Nocedal, Jorge and Wright, Stephen J.},
  edition={2},
  series={Springer Series in Operations Research and Financial Engineering},
  publisher={Springer},
  address={New York},
  year={2006},
  doi={10.1007/978-0-387-40065-5}
}

@article{shen2025sequential,
  title={Sequential quadratic optimization for solving expectation equality constrained stochastic optimization problems},
  author={Shen, Haoming and Zeng, Yang and Zhou, Baoyu},
  journal={arXiv preprint arXiv:2503.09490},
  year={2025}
}

@article{boob2023stochastic,
  title={Stochastic first-order methods for convex and nonconvex functional constrained optimization},
  author={Boob, Digvijay and Deng, Qi and Lan, Guanghui},
  journal={Mathematical Programming},
  volume={197},
  number={1},
  pages={215--279},
  year={2023},
  publisher={Springer},
  doi={10.1007/s10107-021-01742-y}
}

@article{cui2025twophase,
  title={A two-phase stochastic momentum-based algorithm for nonconvex expectation-constrained optimization},
  author={Cui, Yawen and Wang, Xiao and Xiao, Xiantao},
  journal={Journal of Scientific Computing},
  volume={104},
  number={1},
  pages={16},
  year={2025},
  publisher={Springer},
  doi={10.1007/s10915-025-02941-x}
}

@article{li2024stochastic,
  title={Stochastic inexact augmented {L}agrangian method for nonconvex expectation constrained optimization},
  author={Li, Zichong and Chen, Pin-Yu and Liu, Sijia and Lu, Songtao and Xu, Yangyang},
  journal={Computational Optimization and Applications},
  volume={87},
  number={1},
  pages={117--147},
  year={2024},
  publisher={Springer},
  doi={10.1007/s10589-023-00521-z}
}

@article{yang2026single,
  title={Single-loop algorithms for stochastic non-convex optimization with weakly-convex constraints},
  author={Yang, Ming and Li, Gang and Hu, Quanqi and Lin, Qihang and Yang, Tianbao},
  journal={Transactions on Machine Learning Research},
  year={2026},
  url={https://openreview.net/forum?id=aCgOR2KvAI}
}

@inproceedings{ma2020quadratically,
  title={Quadratically regularized subgradient methods for weakly convex optimization with weakly convex constraints},
  author={Ma, Runchao and Lin, Qihang and Yang, Tianbao},
  booktitle={Proceedings of the 37th International Conference on Machine Learning},
  series={Proceedings of Machine Learning Research},
  volume={119},
  pages={6554--6564},
  year={2020},
  publisher={PMLR}
}

@inproceedings{huang2023oracle,
  title={Oracle complexity of single-loop switching subgradient methods for non-smooth weakly convex functional constrained optimization},
  author={Huang, Yankun and Lin, Qihang},
  booktitle={Advances in Neural Information Processing Systems},
  volume={36},
  pages={61327--61340},
  year={2023}
}

@article{cui2026fletcher,
  title={A {F}letcher's augmented {L}agrangian-based stochastic first-order method for nonconvex equality-constrained optimization},
  author={Cui, Yawen and Shi, Qiankun and Wang, Xiao and Xiao, Xiantao},
  journal={arXiv preprint arXiv:2606.28230},
  year={2026}
}

@article{shi2025adaptive,
  title={Adaptive directional decomposition methods for nonconvex constrained optimization},
  author={Shi, Qiankun and Wang, Xiao},
  journal={arXiv preprint arXiv:2511.03210},
  year={2025}
}

@article{facchinei2023stochastic,
  title={Stochastic approximation for expectation objective and expectation inequality-constrained nonconvex optimization},
  author={Facchinei, Francisco and Kungurtsev, Vyacheslav},
  journal={arXiv preprint arXiv:2307.02943},
  year={2023}
}

@article{chen2021solving,
  title={Solving stochastic compositional optimization is nearly as easy as solving stochastic optimization},
  author={Chen, Tianyi and Sun, Yuejiao and Yin, Wotao},
  journal={IEEE Transactions on Signal Processing},
  volume={69},
  pages={4937--4948},
  year={2021},
  doi={10.1109/TSP.2021.3092377}
}

@article{basir2022physics,
  title={Physics and equality constrained artificial neural networks: Application to forward and inverse problems with multi-fidelity data fusion},
  author={Basir, Shamsulhaq and Senocak, Inanc},
  journal={Journal of Computational Physics},
  volume={463},
  pages={111301},
  year={2022},
  publisher={Elsevier}
}

@article{rigollet2011neyman,
  title={{N}eyman--{P}earson classification, convexity and stochastic constraints},
  author={Rigollet, Philippe and Tong, Xin},
  journal={Journal of Machine Learning Research},
  volume={12},
  number={86},
  pages={2831--2855},
  year={2011}
}

@inproceedings{agarwal2018fair,
  title={A reductions approach to fair classification},
  author={Agarwal, Alekh and Beygelzimer, Alina and Dud{\'\i}k, Miroslav and Langford, John and Wallach, Hanna},
  booktitle={Proceedings of the 35th International Conference on Machine Learning},
  series={Proceedings of Machine Learning Research},
  volume={80},
  pages={60--69},
  year={2018},
  publisher={PMLR}
}

\end{document}